\documentclass[reqno,12pt]{article}

\usepackage[T1]{fontenc}
\usepackage[latin1]{inputenc}
\usepackage{dsfont}
\usepackage{eucal}
\usepackage{mathrsfs}

\usepackage{amsmath, amssymb, amsthm, amsfonts}
\usepackage{stmaryrd}
\usepackage{stackrel}
\usepackage{cancel}

\usepackage[legalpaper, margin=1in]{geometry}
\usepackage{setspace}
\usepackage{longtable}
\usepackage{array}
\usepackage{mdframed}
\usepackage{authblk}
\usepackage[normalem]{ulem}
\usepackage{enumerate}
\usepackage{relsize}

\usepackage{graphicx}
\usepackage{tikz}
\usepackage{xcolor}
\usepackage{psfrag}
\usepackage{epsfig}  

\usepackage[ruled,vlined]{algorithm2e}

\usepackage{hyperref}

\usepackage{pstricks}
\usepackage{ifthen}
\newrgbcolor{kascolor}{.7 .1 .1}
\newrgbcolor{zakcolor}{1 .2 .0}
\newrgbcolor{augucolor}{.1 .1 .7}
\usepackage{csquotes}

\newboolean{DEBUG}
\setboolean{DEBUG}{true}

\ifthenelse {\boolean{DEBUG}}
{}
{}

\ifthenelse {\boolean{DEBUG}}
{}

\ifthenelse {\boolean{DEBUG}}
{}

\def\mycolor(#1){%
   \ifnum#1=2
     green%
   \else
   \ifnum#1=3
     blue%
   \else
   \ifnum#1=4
     red%
   \else
   \ifnum#1=5
     violet%
   \else
   \ifnum#1=6
     yellow%
   \else
   \ifnum#1=7
     purple%
   \else
     black%
   \fi
   \fi
   \fi
   \fi
   \fi
   \fi
   }

\newcommand{\R}{\mathbb{R}}
\newcommand{\N}{\mathbb{N}}

\newcommand{\eps}{\varepsilon}

\newtheorem{theorem}{Theorem}[section]
\newtheorem{proposition}[theorem]{Proposition}
\newtheorem{lemma}[theorem]{Lemma}
\newtheorem{definition}[theorem]{Definition}
\newtheorem{corollary}[theorem]{Corollary}

\theoremstyle{definition}
\newtheorem{remark}[theorem]{Remark}

\title{Entropy optimal transport with integrable costs: duality and convergence of the Sinkhorn algorithm}
\author[1]{Zachary Brannan}
\author[2]{Augusto Gerolin}

\affil[1]{Department of Mathematics and Statistics, University of Ottawa}
\affil[2]{Instituto de Mat\'atica Pura e Aplicada, Rio de Janeiro}

\begin{document}
\maketitle
\begin{abstract}
We study entropic optimal transport on Polish probability spaces
for Borel measurable costs satisfying an integrable separable lower bound and
$c\in L^1(\mu\otimes\nu)$.
Our main result establishes strong convergence of dual maximizing
sequences: for every fixed regularization parameter
$\varepsilon>0$, every maximizing sequence converges in
$L^1(\mu)\times L^1(\nu)$ to the Schr\"odinger potentials,
after fixing the additive normalization.
This conclusion requires neither continuity of the cost,
uniform bounds on its marginal averages, nor positive
exponential moments.
Our approach is based on a direct variational analysis of the
dual functional. It also provides a proof of dual attainment
for integrable costs admitting an integrable separable lower
bound and recovers the Gibbs representation of the unique
optimal coupling. Our approach identifies the limit of vanishing
regularization with the transport dual whose constraint holds almost everywhere for
the product measure and explains its relation to classical Kantorovich transport.
For Sinkhorn's algorithm, the maximizing-sequence theorem
reduces the strong $L^1$ convergence of the normalized potentials
to the convergence of the dual values to the optimum.
The integrability framework includes the quadratic cost
$c(x,y)=|x-y|^2$ in $\mathbb R^d$ whenever the marginals have
finite second moments.
\end{abstract}

\tableofcontents
\vspace{5mm}

\section{Introduction}

Let $X$ and $Y$ be Polish spaces, $\mu\in\mathcal P(X)$, $\nu\in\mathcal P(Y)$ be probability measures, and  $c:X\times Y\to \mathbb R\cup\lbrace +\infty\rbrace$ 
be a cost function. We study entropic optimal transport~\cite{Cut13, GalSal, Schro1931} (see also, \cite{leonard2014,NelNM,Zam86}) with measurable costs under
integrability assumptions, focusing on dual attainment and the strong $L^1$ convergence of maximizing sequences.

For $\varepsilon>0$, we consider the primal problem,
\begin{equation}\label{Primal}\tag{P}
\mathrm{OT}_\eps(c, \mu, \nu) := \inf_{\gamma \in \Pi(\mu, \nu)} P_\eps(\gamma) =  \inf_{\gamma \in \Pi(\mu, \nu)} \int_{X\times Y} c(x, y) \, d\gamma + \eps \mathrm{KL}(\gamma \,\vert \vert \, \mu\otimes \nu),
\end{equation}
where $\Pi(\mu,\nu)$ denotes the set of couplings (or transport plans) between $\mu$ and $\nu$. For finite nonnegative measures $\rho_1$ and $\rho_2$ on a
measurable space $Z$, we use the generalized Kullback--Leibler
divergence (with the convention $0\ln0=0$). 
\[
\mathrm{KL}(\rho_1\,\Vert\,\rho_2)
:=
\begin{cases}
\displaystyle
\int_Z
\ln\left(\frac{d\rho_1}{d\rho_2}\right)\,d\rho_1
-\rho_1(Z)+\rho_2(Z),
& \rho_1\ll\rho_2,\\[2mm]
+\infty,
& \text{otherwise}.
\end{cases}
\] 

Under the assumptions stated below, the unique minimizer
$\gamma_\varepsilon^*$ in~\eqref{Primal} has the following Gibbs representation
\begin{equation}\label{eq:gibbs-representation}
\frac{d\gamma_\varepsilon^*}{d(\mu\otimes\nu)}(x,y)
=
\exp\left(
\frac{
u_\varepsilon^*(x)+v_\varepsilon^*(y)-c(x,y)
}{\varepsilon}
\right)
\qquad
(\mu\otimes\nu)\text{-a.e.},
\end{equation}
where $\frac{d\gamma_\varepsilon^*}{d(\mu\otimes\nu)}$ denotes the Radon-Nikodym derivative of $d\gamma_\varepsilon^*$ with respect to the product measure $\mu\otimes\nu$,
$u_\varepsilon^*\in L^1(\mu)$ and
$v_\varepsilon^*\in L^1(\nu)$ are maximisers of the dual problem,
\begin{equation}\label{eq:dualproblem}\tag{D}
\sup_{u,v}D_\varepsilon(u,v) := \sup_{(u,v)\in L^1(\mu)\times L^1(\nu)}
\int_X u\,d\mu+\int_Y v\,d\nu
-
\varepsilon
\int_{X\times Y}
\exp\left(
\frac{u+v-c}{\varepsilon}
\right)\,d(\mu\otimes\nu)
+\varepsilon.
\end{equation}
The functions
$u_\varepsilon^*$ and $v_\varepsilon^*$ are called
Schr\"odinger potentials. They are unique up to the transformation
$(u,v)\mapsto(u+t,v-t)$, with $t\in\mathbb R$.

The Gibbs representation~\eqref{eq:gibbs-representation}
suggests approaching the primal problem through its dual
potentials. Our first question therefore concerns dual attainment:
\begin{quote}
\emph{\textsc{(Q1)}
Under which integrability assumptions on $c$ does
the dual problem~\eqref{eq:dualproblem} admit maximisers
in $L^1(\mu)\times L^1(\nu)$, and can these maximisers be
obtained by a direct variational argument?}
\end{quote}

In classical optimal transport
\cite{FigalliGlaudobook,Santabook,Vil03,VilON},
a familiar sufficient framework for the existence of
integrable Kantorovich potentials is given by a nonnegative
lower semicontinuous cost admitting an integrable separable upper bound: $c(x,y)\leq a(x)+b(y)$, for $a\in L^1(\mu)$ and $b\in L^1(\nu)$ see, for instance, \cite{Kel}.
This comparison motivates the study of the entropic dual
under weaker control on the cost.

Dual attainment also provides a route to the primal problem.
Given a dual maximizing pair, the Gibbs
formula~\eqref{eq:gibbs-representation} defines a candidate
coupling. To identify it as a primal optimizer, one must verify
the marginal constraints and establish equality between the
primal and dual values. This leads to the complementary question:

\begin{quote}
\emph{\textsc{(Q2)}
Under which integrability assumptions on the cost function $c$
does problem~\eqref{Primal} admit a minimizer, and how can this
minimizer be characterized?}
\end{quote}

Our basic assumptions are,
\begin{equation}\label{eq:cost-assumptions}\tag{H}
\begin{aligned}
&c\in L^1(\mu\otimes\nu) \quad \text{ and } \quad c(x,y)\geq\phi(x)+\psi(y)
\quad\text{for all }(x,y)\in X\times Y,
\end{aligned}
\end{equation}
for some $\phi\in L^1(\mu)$ and $\psi\in L^1(\nu)$.
In particular, these assumptions include every nonnegative
cost in $L^1(\mu\otimes\nu)$.
The separable lower bound and the admissible competitor
$\mu\otimes\nu$ ensure that
$\mathrm{OT}_{\varepsilon}(c,\mu,\nu)$ in~\eqref{Primal} is finite.

The connection between $(Q1)$ and $(Q2)$ is expressed by the
Schr\"odinger system, i.e. equations~\eqref{XEntropicTransform} and \eqref{YEntropicTransform} below. Under~\eqref{eq:cost-assumptions}, an
integrable dual maximizing pair must maximize the dual functional
with respect to each potential separately, and therefore satisfies
\begin{align}
u_\eps^*(x)
&=
-\eps\ln\left(
\int_Y
\exp\left(\frac{v_\eps^*(y)-c(x,y)}{\eps}\right)\,d\nu(y)
\right),
\qquad \mu\text{-a.e.},
\label{XEntropicTransform}
\\
v_\eps^*(y)
&=
-\eps\ln\left(
\int_X
\exp\left(\frac{u_\eps^*(x)-c(x,y)}{\eps}\right)\,d\mu(x)
\right),
\qquad \nu\text{-a.e.}
\label{YEntropicTransform}
\end{align}
These equations are precisely the marginal constraints for the
Gibbs measure in~\eqref{eq:gibbs-representation}.
Evaluating the primal functional at this measure gives the
dual value. The Schr\"odinger system~\eqref{XEntropicTransform}-\eqref{YEntropicTransform} define an iterative approximation procedure to compute numerical realizations of~\eqref{Primal}.\vspace{2mm}

\noindent
\textbf{Sinkhorn algorithm.} For fixed $\eps>0$, initiliseing from a pair $(u_{0},v_{0})$ with $D_{\eps}(u_n,v_n)<+\infty$, we define a sequence $\{(u_n,v_n)\}_{n\in\N}$ that alternately
maximizes the dual functional with respect to $u$ and $v$, i.e.
\begin{align}
u_{n+1}(x)
&=
-\eps\ln\left(
\int_Y
\exp\left(\frac{v_n(y)-c(x,y)}{\eps}\right)\,d\nu(y)
\right),
\qquad \mu\text{-a.e.},
\label{XSinkhorn}
\\
v_{n+1}(y)
&=
-\eps\ln\left(
\int_X
\exp\left(\frac{u_{n+1}(x)-c(x,y)}{\eps}\right)\,d\mu(x)
\right),
\qquad \nu\text{-a.e.}
\label{YSinkhorn}
\end{align}
This alternating maximization is the Sinkhorn algorithm 
\cite{Sin64}, see also \cite{BorLewNus94, FraLor89, DMaGer19, DMaGer20, sinkno67} as well as the survey paper \cite{Idel16}.

Since the dual functional is invariant under
$(u,v)\mapsto(u+t,v-t)$, $t\in\mathbb R$, convergence of the
individual potentials must be understood after fixing this
additive freedom. We use the normalization $\int_Yv\,d\nu=0$.
This motivates a question about arbitrary maximizing sequences
and its application to Sinkhorn's algorithm:
\begin{quote}
\emph{\textsc{(Q3)}
Does convergence of the dual values to the optimum imply
strong $L^1$ convergence of the normalized potentials?
Can this principle be applied to prove guarantees of convergence for the Sinkhorn's algorithm
under the same integrability assumptions on the cost?}
\end{quote}

The main convergence result considered here concerns
maximizing sequences at a fixed $\varepsilon>0$.
For a measurable cost $c\in L^1(\mu\otimes\nu)$ satifying \eqref{eq:cost-assumptions}, we prove that every maximizing
sequence for~\eqref{eq:dualproblem} converges strongly to the
optimal potentials after fixing the additive normalization.
More precisely, if
\[
D_\varepsilon(u_n,v_n)\longrightarrow
\sup_{u,v}D_\varepsilon(u,v),
\qquad
\int_Y v_n\,d\nu
=
\int_Y v_\varepsilon^*\,d\nu
=
0,
\]
then $\Vert u_n-u_\varepsilon^*\Vert_{L^1(\mu)}
+
\Vert v_n-v_\varepsilon^*\Vert_{L^1(\nu)}
\longrightarrow0$.
This conclusion requires neither uniform bounds on the
marginal averages of $c$ nor finite exponential moments. 

The relevance of the integrability assumption becomes particularly
clear for quadratic costs. If $c(x,y)=|x-y|^2$, finite second moments
of the marginals $\mu$ and $\nu$ ensure that $c\in L^1(\mu\otimes\nu)$, while allowing
heavy-tailed measures without positive quadratic exponential moments.
Our convergence analysis is therefore formulated in a setting
that does not require the exponential integrability conditions (e.g., $e^{\beta c}\in L^1(\mu\otimes\nu)$
for every $\beta>0$)
appearing in several strong convergence theorems for Sinkhorn's
algorithm.

Finally, we investigate how these optimizers behave as $\eps\to0^+$,
with the aim of relating entropic optimal transport to an
optimal transport problem.
This passage requires compactness estimates that remain uniform
as the regularization vanishes.
For measurable costs, identifying the limiting problem
also requires care, since the entropic problem depends only on
the $\mu\otimes\nu$-almost-everywhere equivalence class of $c$.
These considerations lead to our final question:
\begin{quote}
\emph{\textsc{(Q4)}
Which compactness properties of the normalized Schr\"odinger
potentials remain uniform as $\varepsilon\downarrow0$,
and which transport problem is selected by the
vanishing-entropy limit when the cost is merely measurable?}
\end{quote}

\subsection{Statement of main results and related work}

We present six results addressing these four questions. The first statement regards the existence of the maximiser for the dual problem~\eqref{eq:dualproblem} via the Direct method of Calculus of Variations.
\vspace{2mm}

\noindent
\textbf{(Q1)-(Q2) Primal and dual attainment.}

\begin{theorem}[Existence of Dual Maximisers]\label{thm:intro-existance}
Let $X$ and $Y$ be Polish spaces,
$\mu\in\mathcal P(X)$ and $\nu\in\mathcal P(Y)$ be probability measures, $\eps > 0$ and $c:X\times Y\to\mathbb R\cup\{+\infty\}$
be a Borel measurable cost that
satisfies \eqref{eq:cost-assumptions}.
Then the dual problem ~\eqref{eq:dualproblem} admits maximisers
$(u_\varepsilon^*,v_\varepsilon^*)
\in L^1(\mu)\times L^1(\nu)$.
\end{theorem}

The previous existence result provides the complete characterisation between Shannon-entropy regularized primal~\eqref{Primal} and dual~\eqref{eq:dualproblem} problems.

\begin{theorem}[Equivalence and Duality]
\label{thm:intro-attainment}
Fix $\eps > 0$. Let $X$ and $Y$ be Polish spaces, let
$\mu\in\mathcal P(X)$ and $\nu\in\mathcal P(Y)$,
and let $c:X\times Y\to\mathbb R\cup\{+\infty\}$
be a Borel measurable cost satisfying
\eqref{eq:cost-assumptions}. The following are equivalent:
\begin{enumerate}
\item \emph{(Maximisers)} The couple $(u^*_\eps, v^*_\eps) \in L^1(\mu)\times L^1(\nu)$ are maximisers of the Dual problem.
\item \emph{(Fixed Points)} The couple $(u^*_\eps, v^*_\eps)$ are fixed points of the Schr\"odinger system \begin{align*}
u^*_\eps(x) &= -\eps \ln\left(\int_Y \exp\left( \frac{v^*_\eps(y) - c(x, y)}{\eps} \right) d\nu(y) \right), \,\;\; \mu-a.e.\\
v^*_\eps(x) &= -\eps \ln\left(\int_X \exp\left( \frac{u_\eps^*(x) - c(x, y)}{\eps} \right) d\mu(x) \right),\,\;\;\nu-a.e.
\end{align*}
\item \emph{(Gibbs state)} $\gamma(u_\eps^*, v_\eps^*) = \exp\left(\frac{u_\eps^*(x) + v_\eps^*(y) - c(x, y)}{\eps} \right)\mu\otimes\nu \in \Pi(\mu, \nu)$
\item \emph{(Strong Duality)} $D_\eps(u^*_\eps, v^*_\eps) = \mathrm{OT}_\eps[c, \mu, \nu]$
\end{enumerate}
\end{theorem}

Existence and duality under these hypotheses are already
covered by the general theory, existence of a minimiser in \eqref{Primal} was studies under various hypotheses in \cite{Csi75, BorLewNus94, GigTamBB18, RusIPFP} amongst others. Of particular relevance,
Nutz \cite[Theorems~4.2 and~4.7]{NutzLectureNotes}
establishes the Gibbs representation, integrability of the
potentials, and dual attainment for nonnegative integrable
cost.
Remark~4.4 in~\cite{NutzLectureNotes} treats integrable separable shifts
of the cost. Indeed, applying this observation to $\widetilde c(x,y)
=
c(x,y)-\phi(x)-\psi(y)\geq0$
extends these conclusions to the signed setting
in~\eqref{eq:cost-assumptions}. Our contribution at this stage is a direct variational proof
that provides the estimates used in the subsequent
convergence analysis of maximizing sequences and
Sinkhorn iterates.

Several works provide the context for this approach.
For bounded Borel costs, Di Marino and Gerolin
\cite[Theorems~2.8 and~3.1]{DMaGer19}
develop an optimal transport approach to dual attainment
and Sinkhorn convergence, based on estimates for the
entropic transforms.
Brizzi, De Pascale and Kausamo
\cite{BriDePKau2025}
study nonnegative lower semicontinuous costs with uniformly
bounded marginal averages. Under this hypothesis, they
establish dual attainment and convergence of Sinkhorn
potentials, and investigate the vanishing-entropy limit
through a suitable relaxation of the cost.

For continuous nonnegative costs, Nutz and Wiesel
\cite[Corollary~3.2]{NutWie23}
deduce total-variation convergence of the Sinkhorn transport
plans from their stability theory under the assumption $e^{\beta c}\in L^1(\mu\otimes\nu)$ for some $\beta>0$.\vspace{5mm}

\noindent
\textbf{(Q3) Strong convergence of maximizing sequences.} The next result strengthens dual attainment by describing
every maximizing sequence. The regularization parameter
is fixed throughout this statement.

\begin{theorem}[Strong convergence of maximizing sequences]
\label{thm:intro-maximizing}
Let $X$ and $Y$ be Polish spaces, let
$\mu\in\mathcal P(X)$ and $\nu\in\mathcal P(Y)$ be probability measures,
and let
$c:X\times Y\to\mathbb R\cup\{+\infty\}$
be a Borel measurable cost satisfying
\eqref{eq:cost-assumptions} and fix $\varepsilon>0$.
Further, let $(u_\varepsilon^*,v_\varepsilon^*)$ be the dual maximisers in \eqref{eq:dualproblem} for $(c, \mu, \nu, \eps)$ normalized by
\[
\int_Y v_\varepsilon^*\,d\nu=0.
\]
Suppose that
$(u_n,v_n)\subset L^1(\mu)\times L^1(\nu)$ satisfies $D_\varepsilon(u_n,v_n)\longrightarrow \mathrm{OT}_\eps(c, \mu, \nu)$ and
define $m_n:=\int_Y v_n\,d\nu$,
$\widehat u_n:=u_n+m_n$, $\widehat v_n:=v_n-m_n$.
Then, $\Vert \widehat u_n-u_\varepsilon^*\|_{L^1(\mu)}+\|\widehat v_n-v_\varepsilon^*\|_{L^1(\nu)}
\longrightarrow0$ and,
in particular,
\[
u_n(x)+v_n(y)
\longrightarrow
u_\varepsilon^*(x)+v_\varepsilon^*(y)
\quad\text{strongly in }L^1(\mu\otimes\nu).
\]
Moreover, the associated Gibbs measure converges in Kullback-Leibler to the optimal Coupling, it follows the densities converge strongly:
\[
\mathrm{KL}\left(\gamma_\varepsilon^*\,\big|\big|\,\exp\left(\frac{u_n+v_n-c}{\varepsilon}\right)\mu\otimes\nu  \ \right) , \;\left\|
\exp\left(\frac{u_n+v_n-c}{\varepsilon}\right)
-
\frac{d\gamma_\varepsilon^*}{d\mu\otimes\nu}
\right\|_{L^1(\mu\otimes\nu)}
\longrightarrow0.
\]
\end{theorem}

Theorem~\ref{thm:intro-maximizing} applies to arbitrary maximizing
sequences in $L^1(\mu)\times L^1(\nu)$, after fixing the additive
normalization. In particular, the potentials need not be related
by an entropic transform, and the associated Gibbs measures
need not satisfy the marginal constraints.
\vspace{2mm}

\noindent
\textit{Application to Sinkhorn's algorithm.} For $c(x, y)\geq \phi(x) + \psi(y)$ and fixed $\varepsilon>0$, consider the iteration
initialized at some $v_0$ such that there exists $u_0$ with $\mathrm{D}_\eps(u_0, v_0) > - \infty$ (one could take $v_0 = \psi$) and defined by iterations in \eqref{XSinkhorn}--\eqref{YSinkhorn}. As shown below, the integrable-cost assumption ensures that the iterates
are well defined in the corresponding $L^1$ spaces.

\begin{theorem}[Sinkhorn Convergence]
\label{cor:intro-sinkhorn}
Let $X$ and $Y$ be Polishs spaces, let $\mu\in\mathcal{P}(X)$ and $\nu\in\mathcal{P}(Y)$ and cost function $c$ satisfying \eqref{eq:cost-assumptions} and fix
$\varepsilon>0$.
Let $(u_n,v_n)$ be the iterates of this Sinkhorn algorithm given in 
\eqref{XSinkhorn}--\eqref{YSinkhorn} initialised at $(u_0, v_0)$ with $D_\eps(u_n, v_n) > -\infty$.

Then, with 
\[
m_n:=\int_Yv_n\,d\nu,
\qquad
\widehat u_n:=u_n+m_n,
\qquad
\widehat v_n:=v_n-m_n,
\]
one has
\[
\|\widehat u_n-u_\varepsilon^*\|_{L^1(\mu)}
+
\|\widehat v_n-v_\varepsilon^*\|_{L^1(\nu)}
\longrightarrow0.
\]
where $(u_\eps^*, v^*_\eps)$ are maximiser of \eqref{eq:dualproblem} normalised as $\int_Y v^*_\eps d\nu = 0$. Furthermore, the Gibbs probability measures
\[
\gamma_n
:=
\exp\left(
\frac{u_n(x)+v_n(y)-c(x,y)}{\varepsilon}
\right)\mu\otimes\nu,
\qquad n\geq1,
\]
converge to $\gamma_\varepsilon^*$ in total variation and $\mathrm{KL}(\gamma^*_\eps|| \gamma_n) \rightarrow 0$.
\end{theorem}

Qualitative and quantitative convergence
of Sinkhorn's algorithm  has been addressed in recent works using relative entropy
estimates~\cite{ChiConGreTamSemiConcavity,NutGho25},
Hilbert's projective metric~\cite{CheGeoPav} and its extensions to unbounded
settings~\cite{Eckstein2025},
strong concavity estimates for the entropic
semi-dual~\cite{ChiDelVas26} and, stability and contraction
properties of the associated
semigroups~\cite{Akyildiz2026Contraction,DelMor25,DelMoralJasra2026NewTrends}.

Theorem~\ref{cor:intro-sinkhorn} complements these results by
establishing qualitative convergence
under~\eqref{eq:cost-assumptions}, which for nonnegative Borel
costs reduces $c\in L^1(\mu\otimes\nu)$.
For any integrable initialization with finite dual value,
the normalized potentials converge strongly in
$L^1(\mu)\times L^1(\nu)$, and the Gibbs measures converge in
total variation and satisfy
$\mathrm{KL}(\gamma_\eps^*\Vert\gamma_n)\to0$.
The proof combines compactness estimates with the convergence
principle for maximizing sequences in
Theorem~\ref{thm:intro-maximizing}.
\vspace{2mm}

\noindent
\textbf{(Q4)  Identification of the vanishing-entropy limit.} For a measurable cost, as $\eps \downarrow 0$, the limiting dual constraint 
is naturally imposed $\mu\otimes\nu$-almost everywhere.
Define
\[
\mathcal A_{\mu\otimes\nu}(c)
:=
\left\{
(u,v)\in L^1(\mu)\times L^1(\nu):
u(x)+v(y)\leq c(x,y)
\quad \mu\otimes\nu\text{-a.e.}
\right\}.
\]
This constraint is compatible with all transport plans
that are absolutely continuous with respect to $\mu\otimes\nu$.

\begin{theorem}[The measurable-cost vanishing-entropy limit]
\label{thm:intro-zero-limit}
Let $X$ and $Y$ be Polish spaces, let $\mu \in\mathcal{P}(X)$ and $\nu \in \mathcal{P}(Y)$. Assume $c$ is measurable cost satisfying \eqref{eq:cost-assumptions}.
Then
\begin{align*}
\lim_{\varepsilon\downarrow0}\mathrm{OT}_\varepsilon(c,\mu,\nu)
&=
\inf_{\substack{\gamma\in\Pi(\mu,\nu)\\ \gamma\ll \mu\otimes\nu}}
\int_{X\times Y}c\,d\gamma
=
\inf_{\substack{\gamma\in\Pi(\mu,\nu)\\
                 \mathrm{KL}(\gamma\Vert \mu\otimes\nu)<+\infty}}
\int_{X\times Y}c\,d\gamma
\\
&=
\max_{(u,v)\in\mathcal A_{\mu\otimes\nu}(c)}
\left\{
\int_Xu\,d\mu+\int_Yv\,d\nu
\right\}.
\end{align*}
Every weak accumulation point $(u_0,v_0)$ of the normalized
optimal potentials as $\varepsilon\downarrow0$
belongs to $\mathcal A_{\mu\otimes\nu}(c)$ and attains the maximum
in the last expression.
\end{theorem}

The limiting value need not coincide with the classical
Kantorovich value, whose admissible couplings may be singular
with respect to $\mu\otimes\nu$.
For example, let $\mu=\nu$ be Lebesgue measure on $[0,1]$ and
\[
c(x,y)=\mathbf1_{\{x\neq y\}}.
\]
Then $c=1$ $\mu\otimes\nu$-almost everywhere, so that
$\mathrm{OT}_\varepsilon(c,\mu,\nu)=1$ for every $\varepsilon>0$,
whereas the diagonal coupling has classical transport
cost zero; see also
\cite[Example~5.2]{NutWie22}. The product-almost-everywhere dual also appears in
\cite[Proposition~4.1]{BriDePKau2025}
under stronger assumptions on the marginal cost averages.
\vspace{2mm}

\noindent\textbf{(Q4') Compactness uniformly in the regularization parameter.} We next address the compactness part of (Q4). Unlike Theorem~\ref{thm:intro-maximizing}, the following result
concerns optimal potentials for varying
$\varepsilon$.

\begin{theorem}[Uniform integrability of optimal potentials]
\label{thm:intro-uniform}
Let $X$ and $Y$ be Polish spaces, let $\mu \in\mathcal{P}(X)$ and $\nu \in \mathcal{P}(Y)$. Assume $c$ is Borel measurable cost satisfying \eqref{eq:cost-assumptions}.
For every $\varepsilon>0$, let
$(u_\varepsilon^*,v_\varepsilon^*)$ be the dual maximiser
normalized by $\int_Yv_\varepsilon^*\,d\nu=0$. Then the families
$$
\{u_\varepsilon^*:\varepsilon>0\}
\subset L^1(\mu)
\qquad \text{ and }
\qquad \lbrace v_\varepsilon^*:\varepsilon>0\}
\subset L^1(\nu)
$$
are uniformly integrable and relatively weakly compact
in their respective $L^1$ spaces. Consequently, for every sequence
$\varepsilon_n\downarrow0$, there exist a subsequence
$(\varepsilon_{n_k})_{k\in\N}$ and a pair
$(u_0,v_0)\in L^1(\mu)\times L^1(\nu)$ such that $u_{\varepsilon_{n_k}}^*
\rightharpoonup u_0$ in $L^1(\mu)$ and  $v_{\varepsilon_{n_k}}^*
\rightharpoonup v_0$ in $L^1(\nu)$.
\end{theorem}

The estimates underlying this result depend on the
integrability of the marginal cost averages
\[
c_\nu(x):=\int_Yc(x,y)\,d\nu(y),
\qquad
c_\mu(y):=\int_Xc(x,y)\,d\mu(x),
\]
without requiring these functions to be bounded.

We remark that for continuous nonnegative integrable costs,
\cite[Theorem~1.1]{NutWie22}
establishes strong $L^1$ compactness as
$\varepsilon\downarrow0$ and identifies the limits as
Kantorovich potentials.
Here the measurable-cost setting leads to weak $L^1$
compactness and the limiting problem stated in
Theorem~\ref{thm:intro-zero-limit}.\vspace{2mm}

\subsection{Organization of the paper}

The paper is organized as follows.
Section~\ref{sec:analysisdual} introduces the entropic transforms
and their main properties, and develops the a priori estimates
and compactness arguments used to establish dual attainment
(Theorem~\ref{thm:intro-existance}), the primal--dual characterization
(Theorem~\ref{thm:intro-attainment}), and strong $L^1$ convergence
of normalized maximizing sequences
(Theorem~\ref{thm:intro-maximizing}).
Section~\ref{sec:Sinkhorn} applies these results to prove convergence
of the Sinkhorn algorithm.
Finally, Section~\ref{sec:zerotemp} establishes uniform integrability
and relative weak compactness of the normalized optimal potentials,
and identifies their weak accumulation points as the regularization
parameter tends to zero.

\subsection{Main ideas of the proofs}

\textbf{Theorem~\ref{thm:intro-existance}} is proved via the Direct method of Calculus of Variations. After choosing
a suitable maximizing sequence, applying the $(c,\varepsilon)$-transforms,
and fixing the additive normalization,
Lemmas~\ref{Dual:UnifornIntegrabilityOnBoundedSets}
and~\ref{Dual:LocalWeakCompactness} provide a common subsequence
converging weakly in $L^1(E_m,\mu)\times L^1(F_m,\nu)$
for every fixed $m\in\N$, where $E_m\subseteq X$ and $F_m\subseteq Y$ are increasing measurable
sets satisfying $\mu(E_m)\to1$ and $\nu(F_m)\to 1$. The same estimates ensure that the limiting potentials belong to $L^1(\mu)\times L^1(\nu)$. Lemma~\ref{Dual:LocalWeakUpperSemicontinuity} establishes upper semicontinuity of the dual functional along this subsequence and hence attainment of the dual supremum.\vspace{2mm}

\noindent
\textbf{Theorem~\ref{thm:intro-attainment}}
characterizes the optimizers of the primal~\eqref{Primal} and the dual
problems~\eqref{eq:dualproblem}. It is based on the dual attainment in Theorem~\ref{thm:intro-existance} and the variational strategy
of~\cite{DMaGer19}.\vspace{2mm}

\noindent
\textbf{Theorem~\ref{thm:intro-maximizing}} strengthens dual attainment
by establishing the stability of arbitrary maximizing sequences
for each fixed $\varepsilon>0$. After imposing the normalization
$\int_Y v_n\,d\nu=\int_Y v_\varepsilon^*\,d\nu=0$, convergence of the
dual values to the optimum implies strong convergence of the
potentials in $L^1(\mu)\times L^1(\nu)$. A key ingredient is the identity
\[
D_\varepsilon(u_\varepsilon^*,v_\varepsilon^*)
-D_\varepsilon(u_n,v_n)
=
\varepsilon\,
\mathrm{KL}(\gamma_\varepsilon^*\Vert\gamma_n),
\qquad
\gamma_n
=
\exp\!\left(\frac{u_n+v_n-c}{\varepsilon}\right)
\mu\otimes\nu,
\]
proved in Lemma~\ref{lemma:AttainmentGapDivergence}. This identity converts convergence of the dual values into
convergence of the Gibbs measures in relative entropy.
Estimates for the entropic transforms then yield the strong
convergence of the normalized potentials. The theorem therefore
provides a general convergence principle for dual maximization.\vspace{2mm}

\noindent
The main result of this paper is \textbf{Theorem~\ref{cor:intro-sinkhorn}}, where we apply the general convergence principle of theorem \ref{thm:intro-maximizing} to the output of Sinkhorn's algorithm under
assumption~\eqref{eq:cost-assumptions}.
For every fixed $\varepsilon>0$ and every integrable initialization
with finite dual value, the Sinkhorn algorithm converges in Dual value which by theorem \ref{thm:intro-maximizing} is sufficient for strong convergence in $L^1$. The closure of the dual gap is obtained through uniform integrability estimates - the lack convergence in the dual gap is equivalent to no uniformly integrable subsequences existing. These estimates are obtained through comparison sequences that are constructed using the monotonicity of the $(c, \eps)$ transform under the partial ordering $u_1 \leq u_2$ $\mu-$a.e. and that this ordering can be propagated throughout the Sinkhorn iterates using induction.\vspace{2mm}

\noindent
\noindent
Finally, \textbf{Theorem~\ref{thm:intro-uniform}} establishes uniform
integrability of the normalized potentials in $\eps >0$, and hence relative
weak compactness in $L^1(\mu)\times L^1(\nu)$. Its proof combines
upper and lower bounds for the entropic transforms with the
prescribed marginals of the optimal Gibbs measures. \textbf{Theorem~\ref{thm:intro-zero-limit}} identifies every weak
accumulation point as $\varepsilon\downarrow0$ as a maximiser
of the limiting dual problem. 

The key observation, obtained
from Jensen's inequality, is that every such limit $(u_0,v_0)$
satisfies $u_0(x)+v_0(y)\leq c(x,y)$
$(\mu\otimes\nu)$-almost everywhere.
Entropic duality, Theorem~\ref{thm:intro-attainment} (iv), the limit
in these integrals by weak convergence and weak-duality inequalities of Lemma~\ref{Zero:WeakDuality} yields optimality of $(u_0,v_0)$.
When $c$ is continuous, these limits admit representatives
that are Kantorovich potentials for the classical optimal transport
problem, recovering the identification of limiting potentials
established in~\cite[Theorem~1.1]{NutWie22}.

\section{Analysis of the dual problem}\label{sec:analysisdual}

Let $\eps>0$, $X$ and $Y$ be Polish spaces, $\mu\in\mathcal P(X)$, $\nu\in\mathcal P(Y)$ be probability measures, and  $c:X\times Y\to \mathbb R\cup\lbrace +\infty\rbrace$ 
be a cost function. Assume that $(c, \mu, \nu)$ satisfy the assumptions of \eqref{eq:cost-assumptions}. 

Given $(u, v) \in L^1(\mu)\times L^1(\nu)$ with $D_{\eps}(u,v)>-\infty$, we say that a finite measure $\gamma\equiv \gamma[c, \eps]\in \mathcal{M}_+(X\times Y)$ is a Gibbs measure of $c$ at temperature $\eps$ if,
\begin{equation}
\gamma\equiv \gamma[c, \eps](u, v) = \exp\left( \frac{u(x) + v(y) - c(x, y)}{\eps} \right)\mu\otimes\nu.
\end{equation}
Going forward we drop the mention of $c$ and $\eps$ when they are clear from context.

\subsection{$(c, \eps)$-transform and a priori estimates}\label{Preliminaries}

\begin{lemma}\label{cepsTransformExistanceUniqueness}
Let $\eps>0$, $X$ and $Y$ be Polish spaces, $\mu\in\mathcal P(X)$, $\nu\in\mathcal P(Y)$ be probability measures, and  $c:X\times Y\to \mathbb R\cup\lbrace +\infty\rbrace$ 
be a cost function satisfying \eqref{eq:cost-assumptions}. Fix $u \in L^1(\mu)$ such that there exists some $g \in L^1(\nu)$ with $D_\eps(u, g) > -\infty$, then the dual problem introduced in~\eqref{eq:dualproblem} optimised over $v \in L^1(\nu)$,
\begin{equation}\label{Dual:TransformIsOptimal}
\sup_{v \in L^1(\nu)} D_\eps(u, v),
\end{equation}
admits a unique maximiser, $u^{(c,\eps)}$, of analytical form,
$$
u^{(c, \eps)}(y) = -\eps \ln \left(\int_{X} \exp\left( \frac{u(x) - c(x, y)}{\eps}\right) d\mu(x) \right).
$$
Analogously, for fixed $v \in L^1(\nu)$, assume that there exists $f\in L^1(\mu)$ with $\mathrm{D}_\eps(f, v) > -\infty$, then the variational problem,
$$
\sup_{u \in L^1(\mu)} D_\eps(u, v),
$$
admits the unique maximiser, 
$$
v^{(c, \eps)}(x)  = -\eps \ln \left(\int_{Y} \exp\left( \frac{v(y) - c(x, y)}{\eps}\right) d\nu(y) \right).
$$
\end{lemma}
\begin{proof}
If $u^{(c, \eps)} \in L^1(\nu)$ then it must be a maximiser. By strict concavity of $f: (0, +\infty) \rightarrow \R$, $f(t) = t - A\eps \exp\left(\frac{t}{\eps} \right)$ for $\eps, A > 0$, the unique maximiser is given by $x = - \eps \ln(A)$. If we rewrite,
$$
A(y) = \int_{X} \exp\left( \frac{u(x) - c(x, y)}{\eps}\right) d\mu(x),
$$
Then it is clear if $v^*$ is admissible, then it is maximal. Further by strict convexity, we would have uniqueness up to $\nu$-negligible sets and thus in $L^1(\nu)$. 

To prove admissibility it is sufficient to show that $v^* (y)- g(y) \in L^1(\nu)$. We show this is pointwise bounded above and below by $L^1(\nu)$ functions. By Jensen's inequality on the convex function $- \ln(\, \cdot)$ and through Fubini's theorem on $c\in L^1(\mu\otimes\nu)$,
$$
v^*(y)- g(y)  \leq -g(y) + \int_{X} c(x, y)\, d\mu - \int_{X} u(x) d\mu \in L^1(\nu).
$$
For a lower bound, we use that $-\ln(x) \geq 1 - x$ for all $x \in (0, + \infty)$
\begin{align*}
v^* - g(y) = -\eps \ln\left( \int_{X} \exp\left( \frac{u(x) + g(y) - c(x, y)}{\eps}\right) d\mu(x) \right) \\
\geq \eps - \eps \int_{X}  \exp\left( \frac{u(x) + g(y) - c(x, y)}{\eps}\right) d\mu(x) \in L^1(\nu).
\end{align*}
Where the lower bound being $L^1(\nu)$ is forced by the assumption $D_\eps(u, g) > - \infty$. The proof for $v^{(c, \eps)}$ follows by symmetry.

\end{proof}

The previous lemma guarantees that the $(c,\eps)-$transform is well-defined in cases of interest.

\begin{definition}[$(c,\varepsilon)$-transform]
Let $\eps>0$,  $X$ and $Y$ be Polish spaces, $\mu\in\mathcal P(X)$, $\nu\in\mathcal P(Y)$ be probability measures, and  $c:X\times Y\to \mathbb R\cup\lbrace +\infty\rbrace$ 
be a cost function satisfying \eqref{eq:cost-assumptions}. Consider the sets $S_\eps(\mu) \subseteq L^1(\mu)$ and $S_\eps(\nu) \subseteq L^1(\nu)$ defined as,
$$
S_\eps(\mu) = \left\{u \in L^1(\mu) \,:\, \exists \, v\in L^1(\nu)\,\, s.t.\,\, \mathrm{D}_\eps(u, v) > - \infty\right\},
$$
$$
S_\eps(\nu) = \left\{v \in L^1(\nu) \,:\, \exists \, u\in L^1(\mu)\,\, s.t.\,\, \mathrm{D}_\eps(u, v) > - \infty\right\}.
$$

\noindent We define the function , $F[c, \eps](\cdot) : S_\eps(\mu) \rightarrow S_\eps(\nu)$ as,
$$
F[c, \eps](u)(y) = -\eps \ln \left(\int_{X} \exp\left( \frac{u(x) - c(x, y)}{\eps}\right) d\mu(x) \right).
$$
Equivalently, for $v \in S_\eps(\nu)$, we define $G[c, \eps](\cdot):S_\eps(\nu) \rightarrow S_\eps(\mu)$ as,
$$
G[c, \eps](v)(x) = -\eps \ln \left(\int_{Y} \exp\left( \frac{v(y) - c(x, y)}{\eps}\right) d\nu(y) \right).
$$
Going forward, we identify,
$$
F[c, \eps](u)(y) = u^{(c, \eps)}(y), \;\;\; G[c, \eps](v)(x) = v^{(c, \eps)}(x),
$$
which is consistent with the definition of $c$-transform~\cite{AmbGigSav, FigalliGlaudobook,Vil03,VilON}.
\end{definition}

Below we collect some fundamental properties of the $(c, \eps)-$transform.
\begin{proposition}[Properties of the $(c,\eps)$-transform]
\label{Dual:TransformProperties}
Let $\eps>0$, let $X,Y$ be Polish spaces, and let
$\mu\in\mathcal P(X)$ and $\nu\in\mathcal P(Y)$.
Assume that the Borel cost
$c:X\times Y\to\R\cup\{+\infty\}$
satisfies~\eqref{eq:cost-assumptions}.
Let $(u,v)\in L^1(\mu)\times L^1(\nu)$ satisfy
$D_\eps(u,v)>-\infty$. Then $u^{(c,\eps)}\in L^1(\nu)$ and
$v^{(c,\eps)}\in L^1(\mu)$, and their iterated transforms
are well-defined in the corresponding $L^1$ spaces.

The following properties hold.
\begin{enumerate}
\item[(i)] \textbf{Improvement of the dual value:} the $(c,\eps)-$transform pairs satisfy
\[
\begin{aligned}
D_\eps\bigl(u,u^{(c,\eps)}\bigr)
&=
\int_Xu\,d\mu
+\int_Yu^{(c,\eps)}\,d\nu
\ge D_\eps(u,v), \, \forall \, v \in L^1(\nu) ,\\
D_\eps\bigl(v^{(c,\eps)},v\bigr)
&=
\int_Xv^{(c,\eps)}\,d\mu
+\int_Yv\,d\nu
\ge D_\eps(u,v), \, \, \forall \, u\in L^1(\mu).
\end{aligned}
\]

\item[(ii)] \textbf{Integrable upper bounds for the centered transforms:} define
\[
c_\mu(y):=\int_Xc(x,y)\,d\mu(x),
\qquad
c_\nu(x):=\int_Yc(x,y)\,d\nu(y).
\]
Then $c_\mu\in L^1(\nu)$, $c_\nu\in L^1(\mu)$, and
\[
\begin{aligned}
u^{(c,\eps)}-\int_Yu^{(c,\eps)}\,d\nu
&\le c_\mu-D_\eps\bigl(u,u^{(c,\eps)}\bigr)\\
&\le c_\mu-D_\eps(u,v)
\qquad \nu\text{-a.e.},
\end{aligned}
\]
\[
\begin{aligned}
v^{(c,\eps)}-\int_Xv^{(c,\eps)}\,d\mu
&\le c_\nu-D_\eps\bigl(v^{(c,\eps)},v\bigr)\\
&\le c_\nu-D_\eps(u,v)
\qquad \mu\text{-a.e.}
\end{aligned}
\]

\item[(iii)] \textbf{Prescribed marginals:}
the Gibbs measures $\gamma\bigl(u,u^{(c,\eps)}\bigr)$ and
$\gamma\bigl(v^{(c,\eps)},v\bigr)$ are probability measures,
and $\gamma_Y\bigl(u,u^{(c,\eps)}\bigr)=\nu$, $\gamma_X\bigl(v^{(c,\eps)},v\bigr)=\mu$,
where $\gamma_X$ and $\gamma_Y$ denote, respectively, the $X$- and $Y$-marginals of a Gibbs measure
$\gamma$. 

\item[(iv)] \textbf{Densities of marginals for general Gibbs measures:} the marginals of $\gamma(u, v)$ satisfy $\gamma_X(u, v)\ll\mu$ and $\gamma_Y(u, v)\ll\nu$,\, with
\[
\frac{d\gamma_X(u,v)}{d\mu}(x)
=
\exp\left(
\frac{u(x)-v^{(c,\eps)}(x)}{\eps}
\right)
\qquad\text{for }\mu\text{-a.e. }x\in X,
\]
and
\[
\frac{d\gamma_Y(u,v)}{d\nu}(y)
=
\exp\left(
\frac{v(y)-u^{(c,\eps)}(y)}{\eps}
\right)
\qquad\text{for }\nu\text{-a.e. }y\in Y.
\]
\end{enumerate}

\end{proposition}
\begin{proof}
We show the result for $u$ the other results follow by symmetry. For (i), the inequality is immediate from \eqref{Dual:TransformIsOptimal}. That the Dual is the sum of integrals follows from,
\begin{equation}
\gamma(u, u^{(c, \eps)})(X\times Y) = \int_{Y} \int_{X} \exp\left(\frac{u + u^{(c, \eps)} - c}{\eps} \right) d\mu d\nu = \int_Y \exp\left(\frac{u^{(c,\eps)} - u^{(c, \eps)}}{\eps}\right) d\nu = 1.
\end{equation}
For (ii), use Jensen's inequality on the convex function $-\ln(\cdot)$ and apply (i),
\begin{align*}
-\eps\ln\left(\int_X \exp\left(\frac{u - c}{\eps} \right)d\mu \right) - \int_{Y}u^{(c, \eps)}d\nu &\leq \int_{X} c\, d\mu - \int_X u\, d\mu - \int_{Y}u^{(c, \eps)}d\nu\\
&= c_\mu(y) - D_\eps(u, u^{(c, \eps)}) \leq c_\mu(y) - D_\eps(u, v)
\end{align*}
where $c_\mu = \int_X c\, d\mu$ is an $L^1(\nu)$ function by Fubini's theorem as $c \in L^1(\mu\otimes\nu)$. The proof of part $(iii)$ was implicit in the proof that $\gamma(u, u^{(c, \eps)})(X\times Y) = 1 $. Indeed, following the same steps, do not integrate over the space $Y$ for the result.

Finally for $(iv)$ we write,
$$
\frac{d\gamma_X(u, v)}{d\mu}(x) = \int_Y \exp\left( \frac{u + v - c}{\eps} \right) d\nu = \exp\left( \frac{u}{\eps}\right)\int_Y \exp\left( \frac{v - c}{\eps} \right) d\nu.
$$
After identifying the right hand side integral as $\exp\left( - v^{(c, \eps)}/\eps \right)$ we are done.
\end{proof}

\begin{proposition}\label{Dual:TransformLowerBound}
Let $\eps>0$, $X$ and $Y$ be Polish spaces, $\mu\in\mathcal P(X)$, $\nu\in\mathcal P(Y)$ be probability measures, and  $c:X\times Y\to \mathbb R\cup\lbrace +\infty\rbrace$ 
be a cost function satisfying \eqref{eq:cost-assumptions}. For $u \in S_\eps(\mu)$,
\begin{equation}\label{eq:TransformLowerBoundY}
u^{(c, \eps)}(y)-\int_Yu^{(c, \eps)}\,d\nu\ \ge\ \psi(y)-\int_Y\psi\,d\nu-\int_X\widetilde c_{\nu}(x)q_u(x,y)\,d\mu(x)
\end{equation}
where $q_u$ is the density of $\gamma(u, u^{(c, \eps)})(x, y)$ with respect to  $\mu\otimes\nu$ and $\Tilde{c} = c(x, y) -\phi(x) -\psi(y) \geq 0$, $\Tilde{c}_\nu := \int_Y \Tilde{c}(x, y) \, d\nu(y)$ .

Similarly for $v \in S_\eps(\nu)$,
\begin{equation}\label{eq:TransformLowerBoundX}
v^{(c, \eps)}(x) - \int_X v^{(c, \eps)}\, d\mu \geq \phi(x) - \int_X\phi\,d\mu - \int_{Y} \Tilde{c}_\mu(y) q_v(x, y) d\nu(y),
\end{equation}
where $q_v$ is the $\mu\otimes\nu$ density of $\gamma(v^{(c, \eps)}, v)$ and $\Tilde{c}_\mu(y) := \int_X \Tilde{c}(x, y) d\mu(x)$
\end{proposition}

\begin{proof}
We prove \eqref{eq:TransformLowerBoundY}, the proof for \eqref{eq:TransformLowerBoundX} follows by symmetry. We verify that,
\begin{align*}
u^{(c, \eps)}(y) - \int_{Y} u^{(c, \eps)} d\nu &= \int_Y \eps\ln \left(\int_X\exp\left(\frac{u^{c, \eps}(y) + u(x) - c(x, y')}{\eps} \right)d\mu(x)\right)d\nu(y')\\
& = \int_Y \eps\ln \left(\int_X\exp\left(\frac{c(x, y) - c(x, y')}{\eps} \right) q_u(x, y) d\mu(x)\right)d\nu(y')
\end{align*}
By proposition \ref{Dual:TransformProperties} (iii), for $\nu-$a.e. $y\in Y$, $q_u(\cdot, y) d\mu \in \mathcal{P}(X)$. By Jensen's inequality for the concave function $\ln(\cdot)$, for each of these probability measures we get the (possibly $- \infty$) lower bound,
$$
u^{(c, \eps)}(y) - \int_{Y} u^{(c, \eps)} d\nu \geq \int_Y \left(\int_X c(x, y) - c(x, y')q_u(x, y) d\mu(x)\right) d\nu(y')
$$
We maintain the iterated integrations since the integrand is not necessarily $L^1(\mu \otimes \nu)$ in the arguments $(x, y')$, however this integral is well defined as it is pointwise upper bounded by an integrable function. Artificially introducing $\phi$ and $\psi$, using that $c(x, y) \geq \phi(x) + \psi(y)$ we get the pointwise bound,
\begin{align*}
c(x,y) - c(x, y') &= c(x, y) -\phi(x) -\phi(y) -\phi(y') +\phi(x) +\psi(y) +\psi(y')- c(x, y') \\
&\geq \psi(y) - \psi(y') -\Tilde{c}(x, y') 
\end{align*}

\noindent Then we may write,
$$
u^{(c, \eps)}(y) - \int_{Y} u^{(c, \eps)} d\nu \geq \int_Y \int_X\left( \psi(y) - \psi(y') -\Tilde{c}(x, y') \right)q_u(x, y) d\mu(x) d\nu(y'),
$$
Which is still well defined as the upper bound is maintained. Thus by the linearity of the integral and since $\gamma(u, u^{c, \eps})$ has marginal $\nu$ over $Y$,
$$
u^{(c, \eps)}(y) - \int_{Y} u^{(c, \eps)} d\nu \geq  \psi(y) - \int_Y \psi(y') \, d\nu(y') + \int_X -\Tilde{c}(x, y')q_u(x, y) d\mu(x) d\nu(y'),
$$
As the integrand of the integral is a strictly negative function, we apply Tonelli's theorem to switch the order of integration for the desired results.
\end{proof}

\begin{remark}
The lower bound in Proposition~\ref{Dual:TransformLowerBound}, \eqref{eq:TransformLowerBoundY},
may equal $-\infty$, even for $\nu$-almost every $y\in Y$.
To identify the source of this difficulty, write
$\gamma=\gamma(u,u^{(c,\eps)})$ and denote its first marginal
by $\gamma_X$. Tonelli's theorem gives,
\[
\int_Y
\left(
\int_X \widetilde c_\nu(x)
\frac{d\gamma}{d(\mu\otimes\nu)}(x,y)\,d\mu(x)
\right)\,d\nu(y)
=
\int_X\widetilde c_\nu\,d\gamma_X
\in[0,+\infty].
\]
Although $\widetilde c_\nu\in L^1(\mu)$,
assumption~\eqref{eq:cost-assumptions} does not ensure that
$\widetilde c_\nu\in L^1(\gamma_X)$.

An additional exponential integrability assumption would
provide control of this term. Indeed, if
$\int_X e^{\lambda\widetilde c_\nu}\,d\mu<\infty$
for some $\lambda>0$, then 
\[
\int_X\widetilde c_\nu\,d\gamma_X
\leq
\frac{1}{\lambda}
\left(
\mathrm{KL}(\gamma_X\Vert\mu)
+
\ln\int_X e^{\lambda\widetilde c_\nu}\,d\mu
\right),
\]
where the above inequality is obtained
from the Fenchel--Young inequality. Thus, a uniform bound on
$\mathrm{KL}(\gamma_X\Vert\mu)$ would give a uniform bound
on the integrated kernel term.
For the transformed maximizing sequences considered below,
the required control is instead obtained through marginal estimates
and localization.

The equivalent considerations can be made for the lower bound in \eqref{eq:TransformLowerBoundX}.
\end{remark}

\subsection{Localization}\label{Section:MainResults}

\begin{definition}\label{Def:MaximisingSequence}
Let $X$ and $Y$ be Polish spaces, $\mu \in \mathcal{P}(X)$ and $\nu \in \mathcal{P}(Y)$ be probability measures,  $c:X\times Y \rightarrow \R$ be a cost function satisfying \eqref{eq:cost-assumptions}. We say that $\{(s_n, t_n)\}_{t\in\N} \subseteq L^1(\mu) \times L^1(\nu)$ is a \emph{Maximising Sequence} in \eqref{eq:dualproblem}, if $t_n = s_n^{(c, \eps)}$ and
\begin{equation}
0 \leq D_\eps[c, \mu, \nu] - D_\eps(s_n, t_n) \leq \frac{\eps}{2}\left(\frac{1}{ 4^n}\right).
\end{equation}
Further we define $u_n = t_n^{(c, \eps)}$, $v_n = u_n^{(c, \eps)}$,
and two sequences of probability measures of the marginals $\{\mu_n\}_{n\in\N} \subseteq \mathcal{P}(X)$ and $\{\nu_n\}_{n\in\N} \subseteq \mathcal{P}(Y)$,
\begin{equation}
\frac{d\mu_n}{d\mu}(x) = \exp\left( \frac{s_n(x) - u_n(x)}{\eps}\right), \;\;\; \frac{d\nu_n}{d\nu}(y) = \exp\left( \frac{t_n(y) - v_n(y)}{\eps}\right)
\end{equation}

\end{definition}

\begin{proposition}\label{Dual:ConvergingSequenceofPotnentials}
Let $\eps>0$ be a positive number, $X$ and $Y$ be Polish spaces,
$\mu\in\mathcal{P}(X)$ and $\nu\in\mathcal{P}(Y)$ be probability measures. Assume that the Borel cost
$c:X\times Y\to\R$ satisfies~\eqref{eq:cost-assumptions}.
Let
$(s_n,t_n,u_n,v_n,\mu_n,\nu_n)_{n\in\N}$
be as in Definition~\ref{Def:MaximisingSequence}.
Then the following statements hold.
\begin{enumerate}
\item[(i)] \textbf{Preservation of the maximizing property.} The sequence $(u_n,v_n)_{n\in\N}$ is a Maximising Sequence in~\eqref{eq:dualproblem} and 
\[
0\le
D_\eps[c,\mu,\nu]-D_\eps(u_n,v_n)
\le \frac{\eps}{2\,(4^n)}
\qquad\text{for every }n\in\N.
\]

\item[(ii)] \textbf{Uniform integrable upper bounds.} There exist $U\in L^1(\mu)$ and $V\in L^1(\nu)$,
independent of $n$, such that, for every $n\in\N$,
\[
u_n-\int_Xu_n\,d\mu
\le U
 \quad \mu\text{-a.e.} \qquad \text{and} \qquad
v_n-\int_Yv_n\,d\nu
\le V
\quad \nu\text{-a.e.}
\]
More precisely, the centred potentials satisfy
\[
\begin{aligned}
u_n-\int_Xu_n\,d\mu
&\le c_\nu-D_\eps[c,\mu,\nu]+\frac{\eps}{2}
\qquad \mu\text{-a.e.},\\
v_n-\int_Yv_n\,d\nu
&\le c_\mu-D_\eps[c,\mu,\nu]+\frac{\eps}{2}
\qquad \nu\text{-a.e.}
\end{aligned}
\]

\item[(iii)] \textbf{Relative entropy estimates.}
For every $n\in\N$, the relative entropy estimates
\begin{equation}
\mathrm{KL}(\mu\Vert\mu_n)
\le \frac{1}{2\,(4^n)},
\qquad
\mathrm{KL}(\nu\Vert\nu_n)
\le \frac{1}{2\,(4^n)} \quad \text{hold.}
\end{equation}

\item[(iv)] \textbf{Total variation estimates.}
For every $n\in\N$, the total variation estimates
\begin{equation}
\mathrm{TV}(\mu,\mu_n)
\le 2^{-(n+1)},
\qquad
\mathrm{TV}(\nu,\nu_n)
\le 2^{-(n+1)} \quad \text{hold.}
\end{equation}
\end{enumerate}
\end{proposition}

\begin{proof}
(i) This follows from Proposition~\ref{Dual:TransformProperties} (i) since $D_\eps(s_n, t_n) \leq D_\eps(u_n, t_n) \leq D_\eps(u_n, v_n)$.

For (ii), Proposition~\ref{Dual:TransformProperties} (ii) gives
\[
\begin{aligned}
u_n-\int_Xu_n\,d\mu
&\le c_\nu-D_\eps(u_n,t_n)
\le c_\nu-D_\eps[c,\mu,\nu]+\frac{\eps}{2}=:U(x),\\
v_n-\int_Yv_n\,d\nu
&\le c_\mu-D_\eps(u_n,v_n)
\le c_\mu-D_\eps[c,\mu,\nu]+\frac{\eps}{2} =:V(y),
\end{aligned}
\]
where $c_\nu(x):=\int_Yc(x,y)\,d\nu(y)$ and $c_\mu(y):=\int_Xc(x,y)\,d\mu(x)$.
The functions $U$ and $V$ are independent of $n$ and belong to
$L^1(\mu)$ and $L^1(\nu)$, respectively, by Fubini's theorem since $c\in L^1(\mu\otimes\nu)$.

For (iii) we show the bound on $\mu_n$. By Proposition~\ref{Dual:TransformProperties} (iv),
$$
\ln\left( \frac{d\mu_n}{d\mu} \right) = \frac{s_n(x) - u_n(x)}{\eps}.
$$
Then since both $\mu_n$ and $\mu$ are probability measures we write,
$$
\eps\mathrm{KL}(\mu \, \vert\vert \mu_n) = \eps\int_X \ln\left( \frac{d\mu}{d\mu_n}\right) d\mu = \int_X u_n d\mu - \int_{X} s_n \, d\mu = D_\eps(u_n, t_n) - D_\eps(s_n, t_n) \leq  \frac{\eps}{2\,(4^n)},
$$
since $D_\eps[c, \mu, \nu] \geq D_\eps(u_n, t_n)$. The bound for $\nu_n$ follows similarly. For $(iv)$, from Pinsker's inequality (appendix \ref{Theorem:Pinsker}) and part (iii) it is immediate that,
\begin{equation}
\mathrm{TV}(\mu_n, \mu) \leq \sqrt{\frac{1}{2} \mathrm{KL}(\mu\,||\, \mu_n)} \leq \frac{1}{2^{n+1}}.
\end{equation}
\end{proof}

This proposition allows us to control the $\mu$-measure of the sets where $\frac{d\mu_n}{d\mu}$ is significantly smaller than $1$. Indeed these exponentially decaying bounds allow us to consider the set where any element of the tail $\{\mu_n\}_{n \geq m}$, $m \in \N$ is `badly' behaved, and this set has vanishing $\mu$ measure in $m$.

We now use the preceding estimates to establish local weak
compactness of the potentials. To this end, we construct
increasing sets $E_m\subseteq X$ and $F_m\subseteq Y$, with
$\mu(E_m)\to1$ and $\nu(F_m)\to1$, on which the centred
potentials are uniformly integrable.

\begin{lemma}
Let $X$ and $Y$ be Polish spaces, $\mu \in \mathcal{P}(X)$ and $\nu \in \mathcal{P}(Y)$ be probability measures, $c:X\times Y \rightarrow \R$ be a cost function satisfying \eqref{eq:cost-assumptions}. Consider a Maximising Sequence as defined in Definition \ref{Def:MaximisingSequence}. We define the sets $P_n$ and $Q_n$
\begin{equation}
P_n = \{x \in X \, : \, \frac{d\mu_n}{d\mu}(x) \leq \frac{1}{2} \}, \; \; Q_n = \{ y \in Y\, : \, \frac{d\nu_n}{d\nu}(y) \leq \frac{1}{2} \},
\end{equation}
the exceptional sets $A_n$ and $B_n$, and their complements $E_n$ and $F_n$ by,
\begin{equation}
A_n = \bigcup_{i = n}^\infty P_i, \;\;\; B_n = \bigcup_{i = n}^\infty Q_i, \;\;\; E_n=X\setminus A_n,\text{ and } \;\;\;  F_n=Y\setminus B_n.
\end{equation}
Then $\mu(P_n), \nu(Q_n) \leq 2^{-n}$ and $\mu(A_n),\nu(B_n)\le2^{1-n}$. The sets $E_n,F_n$ increase to sets of full measure. For every
$i\ge n$, one has $\frac{d\mu_i}{d\mu}\ge 1/2$ on $E_n$ and $\frac{d\nu_i}{d\nu}\ge 1/2$ on $F_n$.
\end{lemma}
\begin{proof}
By the definition of $P_n$, we have
\[
\mu_n(P_n)
=
\int_{P_n}\frac{d\mu_n}{d\mu}\,d\mu
\le \frac12\mu(P_n).
\]
By
Proposition~\ref{Dual:ConvergingSequenceofPotnentials} (iv),
\[
\tfrac12\mu(P_n)
\le\mu(P_n)-\mu_n(P_n)
\le\mathrm{TV}(\mu,\mu_n)\le2^{-(n+1)}.
\]
The argument for $Q_n$ is identical. Summing over $i\ge n$
gives the bounds on the exceptional sets. Their intersections
are null, so their complements increase to full measure.
Finally, $x\in E_n$ implies $x\notin P_i$ for every $i\ge n$,
and the corresponding assertion holds on $F_n $.
\end{proof}

\subsection{Weak compactness}

\begin{lemma}\label{Dual:UnifornIntegrabilityOnBoundedSets}
Let $X$ and $Y$ be Polish spaces, $\mu \in \mathcal{P}(X)$ and $\nu \in \mathcal{P}(Y)$ be probability measures, $c:X\times Y \rightarrow \R$ be a cost function  satisfying \eqref{eq:cost-assumptions}. Consider a Maximising Sequence as in Definition \ref{Def:MaximisingSequence}. For fixed $m \in \N$, the sets $\left\{ u_n - \int_{X} u_n \, d\mu \right\}_{n\in\N}\subseteq L^1(E_m, \mu)$ and $\left\{ v_n - \int_Y v_n\, d\nu \right\} \subseteq L^1(F_m, \nu)$ are uniformly integrable. Moreover, these centred families are bounded in
$L^1(\mu)$ and $L^1(\nu)$, respectively.
\end{lemma}
\begin{proof}
We provide the proof for $u_n$, the result for $v_n$ follows by symmetry.

By proposition \ref{Dual:ConvergingSequenceofPotnentials} (ii), $\Tilde{u}_n = u_n - \int_{X} u_n \, d\mu$ are uniformly bounded from above by $U \in L^1(X, \mu)$ - and thus $L^1(E_m, \mu)$ - function. The claim holds if we can prove a corresponding lower bound since if $a_m \leq \Tilde{u}_n \leq b_m$ with both families $\{a_m\}_{m \in \N}$ and $\{b_m\}_{m \in \N}$ uniformly integrable, then the claim follows by the inequality $|u_m| \leq |a_m| + |b_m|$.

Fix $m\in\N$. As there are only finitely many $n < m$, by Appendix \ref{App:FiniteUniformIntegrability}, we may assume, without loss of generality, $n \geq m$.

By proposition \ref{Dual:TransformLowerBound}, \eqref{eq:TransformLowerBoundX}, as $u_n = t_n^{(c, \eps)}$, for $ x \in X$,
\begin{align*}
\Tilde{u}_n(x) 
&\geq \phi(x) - \int_X\phi\, d\mu -\int_Y \Tilde{c}_\mu(y) \exp\left(\frac{u_n + t_n - c}{\eps}\right)  d\nu(y) \\
&= \phi(x) - \int_X\phi\, d\mu -\exp\left(\frac{u_n(x) - s_n(x)}{\eps}\right)\int_Y \Tilde{c}_\mu(y) \exp\left(\frac{s_n + t_n - c}{\eps}\right)  d\nu(y).
\end{align*}
By definition of $E_m$, for all $ x\in E_m$, and $n \geq m$,  $\frac{d\mu_n}{d\mu}(x) \geq \frac{1}{2}$. Thus, since $\mu \ll \mu_n$, 
$$
-2 \leq -\frac{d\mu}{d\mu_n}(x) = -\exp\left(\frac{u_n(x) - s_n(x)}{\eps}\right)
$$
and $\Tilde{c} \geq 0$, for $x \in E_m$ and $n \geq m $,
\begin{equation}\label{Existance:InLimitLowerBound}
\Tilde{u}_n( x) \geq \phi(x) - \int_X\phi\, d\mu -2\int_Y \Tilde{c}_\mu(y) \gamma(s_n, t_n)(x, y)d\nu(y)
\end{equation}
Since $(s_n, t_n)$ are a maximising sequence with $t_n = s_n^{(c, \eps)}$, for each $n \in \N$, $\gamma(s_n, t_n) \in \Pi(\mu_n, \nu)$. By proposition \ref{Dual:ConvergingSequenceofPotnentials} (iv), $\mu_n \rightarrow \mu$ in total variation and $\Tilde{c}_\mu \in L^1(\nu)$, thus by Appendix \ref{App:KernalUniformIntegrability}, $\left\{\int_Y \Tilde{c}_\mu(y) \exp\left(\frac{s_n + t_n - c}{\eps}\right)  d\nu\right\}_{n\in\N}$ are uniformly integrable in $L^1(X, \mu)$ (and as a consequence in $L^1(E_m, \mu)$). Further since $\phi(x) -\int_X \phi\, d\mu \in L^1(\mu)$, it is uniformly integrable. We conclude that this lower bound is the sum of uniformly integrable families and so is itself uniformly integrable concluding the proof.

Finally we note that this construction allows for explicit uniform bounds on the global $L^1$ norm, since $\Tilde{u}_n \leq U$ and $\int_X\Tilde{u}_n\,d\mu=0$,
$$
\|\Tilde{u}_n\|_{L^1(\mu)} \leq \int_X |U(x) - \Tilde{u_n}|d\mu + \int_X |U(x)| d\mu \leq 2 \|U\|_{L^1(\mu)} - \int_X u_n \, d\mu = 2 \|U\|_{L^1(\mu)}.
$$
Similarly $\|\Tilde{v}_n\|_{L^1(\nu)} \leq 2\|V\|_{L^1(\nu)}$ where $V$ is the corresponding upper bound from lemma \ref{Dual:ConvergingSequenceofPotnentials} (ii)
\end{proof}

\begin{lemma}[Joint local extraction and global integrability]
\label{Dual:LocalWeakCompactness}
Let $X$ and $Y$ be Polish spaces, $\mu \in \mathcal{P}(X)$ and $\nu \in \mathcal{P}(Y)$ be probability measures, $c:X\times Y \rightarrow \R$ be a cost function  satisfying \eqref{eq:cost-assumptions}.  Let $(s_n,t_n,u_n,v_n)_{n\in\N}$ be the potentials from Definition~\ref{Def:MaximisingSequence}, so that $t_n=s_n^{(c,\eps)}, u_n=t_n^{(c,\eps)}, v_n=u_n^{(c,\eps)}$. Assume that $\int_Yv_n\,d\nu=0$
for every $n\in\N$. Let $E_m\subseteq X$ and $F_m\subseteq Y$ be the
good sets constructed from this sequence.
Then there exist a common subsequence $(n_k)_{k\ge1}$
and functions $f\in L^1(\mu)$, $g\in L^1(\nu)$ such that
\[
u_{n_k}|_{E_m}\rightharpoonup f|_{E_m}
\quad\text{in }L^1(E_m,\mu),
\qquad
v_{n_k}|_{F_m}\rightharpoonup g|_{F_m}
\quad\text{in }L^1(F_m,\nu)
\]
for every fixed $m$.
Moreover, $f\le U$ $\mu$-a.e. on $X$ and
$g\le V$ $\nu$-a.e. on $Y$, where $U:=c_\nu+\frac{\eps}{2}$ and $V:=c_\mu-D_\eps[c,\mu,\nu]+\frac{\eps}{2}$
are the fixed integrable upper bounds for $u_n,v_n$.
\end{lemma}

\begin{proof}
The good sets satisfy
$E_m\subseteq E_{m+1}$, $F_m\subseteq F_{m+1}$,
$\mu(E_m)\longrightarrow1$ and
$\nu(F_m)\longrightarrow1$.
By Lemma~\ref{Dual:UnifornIntegrabilityOnBoundedSets},
the centered potentials are uniformly integrable on
$E_m,F_m$ for every fixed $m$.
The means of $u_n,v_n$ are bounded by our normalisation, so the same is
true of $u_n|_{E_m}$ and $v_n|_{F_m}$.
By the Dunford--Pettis theorem, the sequence of
restricted pairs is relatively weakly compact in
$L^1(E_m,\mu)\times L^1(F_m,\nu)$.

We now construct a single subsequence along which both
potentials converge weakly on every fixed pair of good
sets. We inductively construct infinite sets of indices
$I_0:=\N\supseteq I_1\supseteq I_2\supseteq\cdots$.
Suppose that $I_{m-1}$ has been chosen.
By uniform integrability and the sequential form of
the Dunford--Pettis theorem, we can first extract a
subsequence of
$\{u_n|_{E_m}\}_{n\in I_{m-1}}$
converging weakly in $L^1(E_m,\mu)$.
From the corresponding subsequence of second
potentials, with the same indices, we then extract
a further subsequence converging weakly in
$L^1(F_m,\nu)$.
Denoting the resulting infinite set of indices by
$I_m\subseteq I_{m-1}$, we obtain
$f_m\in L^1(E_m,\mu)$ and $g_m\in L^1(F_m,\nu)$ such that
\[
\begin{aligned}
u_n|_{E_m}&\rightharpoonup f_m
&&\text{in }L^1(E_m,\mu),\\
v_n|_{F_m}&\rightharpoonup g_m
&&\text{in }L^1(F_m,\nu),
\end{aligned}
\qquad n\to\infty,\quad n\in I_m.
\]

To obtain a single subsequence, set $n_0:=0$ and,
for $k\ge1$, define
$n_k:=\min\{n\in I_k:n>n_{k-1}\}$.
Each $I_k$ is infinite, so this choice is possible and
$(n_k)_{k\ge1}$ is strictly increasing.
For every fixed $m$ and every $k\ge m$, we have
$n_k\in I_k\subseteq I_m$.
Thus the tail $(n_k)_{k\ge m}$ is a subsequence of the
indices chosen at stage $m$. Consequently,
\[
u_{n_k}|_{E_m}\rightharpoonup f_m
\quad\text{in }L^1(E_m,\mu),
\qquad
v_{n_k}|_{F_m}\rightharpoonup g_m
\quad\text{in }L^1(F_m,\nu)
\]
for every fixed $m$.

Restriction to a smaller set is weakly continuous:
a bounded test function on the smaller set extends
by zero to the larger set.
Uniqueness of weak limits therefore gives, for all
$m\in\N$,
\[
f_{m+1}|_{E_m}=f_m
\qquad\mu\text{-a.e. on }E_m,
\qquad
g_{m+1}|_{F_m}=g_m
\qquad\nu\text{-a.e. on }F_m.
\]
Choose measurable representatives of the local limits
and set $E_0=F_0=\varnothing$.
Define
\[
f(x):=
\begin{cases}
f_m(x),
& x\in E_m\setminus E_{m-1},\quad m\ge1,\\[1mm]
0,
& x\notin\displaystyle\bigcup_{m\ge1}E_m,
\end{cases}
\,,
\qquad
g(y):=
\begin{cases}
g_m(y),
& y\in F_m\setminus F_{m-1},\quad m\ge1,\\[1mm]
0,
& y\notin\displaystyle\bigcup_{m\ge1}F_m.
\end{cases}
\]
By compatibility of the local limits,
$f|_{E_m}=f_m$ $\mu$-a.e. and
$g|_{F_m}=g_m$ $\nu$-a.e. for every $m$.

We next verify global integrability.
For every $m$, weak lower semicontinuity of the
$L^1$ norm gives
\[
\begin{aligned}
\int_{E_m}|f|\,d\mu+\int_{F_m}|g|\,d\nu
&\le
\liminf_{k\to\infty}
\left(
\int_{E_m}|u_{n_k}|\,d\mu
+
\int_{F_m}|v_{n_k}|\,d\nu
\right)\\
&\le
\sup_n\left(
\|u_n\|_{L^1(\mu)}
+
\|v_n\|_{L^1(\nu)}
\right)
<+\infty.
\end{aligned}
\]
The right-hand side is independent of $m$.
Since $E_m,F_m$ increase to sets of full measure,
monotone convergence yields,
\[
\|f\|_{L^1(\mu)}+\|g\|_{L^1(\nu)}
\le
\sup_n\left(\|u_n\|_{L^1(\mu)}+\|v_n\|_{L^1(\nu)}\right)
\]
We conclude since $u_n \leq U$, $v_n \leq V$, $\int_Y v_n d\nu = 0$ and $\int_X u_n \geq\mathrm{D}_\eps[c, \mu, \nu] - \frac{\eps}{2}$,
$$
\sup_n\left(\|u_n\|_{L^1(\mu)}+\|v_n\|_{L^1(\nu)}\right)\leq 2(\|U\|_{L^1(\mu)}+\|V\|_{L^1(\nu)}) + D_\eps[c, \mu, \nu] -\frac{\eps}{2}.
$$

Hence $f\in L^1(\mu)$ and $g\in L^1(\nu)$.

Finally, the upper bounds pass to the local weak
limits. Indeed, for every nonnegative
$\eta\in L^\infty(E_m,\mu)$,
\[
\int_{E_m}(f-U)\eta\,d\mu
=
\lim_{k\to\infty}
\int_{E_m}(u_{n_k}-U)\eta\,d\mu
\le0.
\]
Taking $\eta=\mathbf1_{\{f>U\}\cap E_m}$ gives
$f\le U$ $\mu$-a.e. on $E_m$.
The same argument gives $g\le V$ $\nu$-a.e. on $F_m$.
Since the good sets increase to sets of full measure,
we conclude that $f\le U$ $\mu$-a.e. on $X$ and
$g\le V$ $\nu$-a.e. on $Y$.
\end{proof}

\begin{lemma}[Upper semicontinuity under local weak convergence]
\label{Dual:LocalWeakUpperSemicontinuity}
Let $\eps>0$, $X$ and $Y$ be Polish spaces, $\mu \in \mathcal{P}(X)$ and $\nu \in \mathcal{P}(Y)$ be probability measures and $c\in L^1(\mu\otimes\nu)$.
Consider $E_m\subseteq X$ and $F_m\subseteq Y$ increasing
measurable sets such that $\mu(E_m)\longrightarrow1$,
$\nu(F_m)\longrightarrow1$. Suppose that
$(u_n,v_n)_{n\in\N}\subseteq L^1(\mu)\times L^1(\nu)$ admits fixed integrable upper bounds
\[
u_n\le U\in L^1(\mu)
\quad\mu\text{-a.e.},
\qquad
v_n\le V\in L^1(\nu)
\quad\nu\text{-a.e.}
\]
Assume that $f\in L^1(\mu)$ and $g\in L^1(\nu)$ satisfy,
for every fixed $m$,
\[
u_n|_{E_m}\rightharpoonup f|_{E_m}
\quad\text{in }L^1(E_m,\mu),
\qquad
v_n|_{F_m}\rightharpoonup g|_{F_m}
\quad\text{in }L^1(F_m,\nu).
\]
Then
\[
D_\eps(f,g)
\ge
\limsup_{n\to\infty}D_\eps(u_n,v_n).
\]
\end{lemma}

\begin{proof}
For each $m\in\N$, define the functional
$D_\eps^{\,m}:L^1(E_m,\mu)\times L^1(F_m,\nu)\to\R\cup\lbrace -\infty\rbrace$ 
\[
\begin{split}
D_\eps^{\,m}(u,v):={}&
\int_{E_m}u\,d\mu+\int_{F_m}v\,d\nu+\eps\\
&-\eps\int_{E_m\times F_m}
\exp\left(
\frac{u(x)+v(y)-c(x,y)}{\eps}
\right)\,d\mu(x)d\nu(y),
\end{split}
\]
allowing the value $-\infty$.
Since $c\in L^1(\mu\otimes\nu)$, the affine map $(u,v)\in L^1(E_m,\mu)\times L^1(F_m,\nu)\longmapsto
\eps^{-1}\left(u(x)+v(y)-c(x,y)\right)\in L^1(E_m\times F_m,\mu\otimes\nu)$
is well defined
and weakly continuous. By
Lemma~\ref{App:WeakUpperSemiContinuityOfD}, the map $L^1(E_m,\mu)\times L^1(F_m,\nu) \mapsto \R$, defineid;
\[
(u,v)\longmapsto
\int_{E_m\times F_m}
\exp\left(
\frac{u(x)+v(y)-c(x,y)}{\eps}
\right)\,d\mu(x)d\nu(y)
\]
is weakly lower semicontinuous. It follows that
$D_\eps^{\,m}$ is weakly upper semicontinuous. The bounds $u_n\le U$ and $v_n\le V$ imply,
\[
D_\eps(u_n,v_n)
\le
D_\eps^{\,m}(u_n,v_n)
+\int_{X\setminus E_m}U\,d\mu
+\int_{Y\setminus F_m}V\,d\nu.
\]
Taking the upper limit in $n$ and using local weak
upper semicontinuity gives for fixed $m\in\N$
\[
\begin{split}
\limsup_{n\to\infty}D_\eps(u_n,v_n)
\le{}&
D_\eps^{\,m}(f,g)
+\int_{X\setminus E_m}U\,d\mu+\int_{Y\setminus F_m}V\,d\nu.
\end{split}
\]
As $m\to\infty$, the two tail integrals tend to zero.
Moreover, the linear terms in $D_\eps^{\,m}(f,g)$
converge by the integrability of $f,g$, while monotone
convergence applies to the nonnegative exponential
integrand. Thus $D_\eps^{\,m}(f,g)\longrightarrow D_\eps(f,g)$
in $\mathbb R\cup\{-\infty\}$.
Passing to the limit in the preceding inequality proves the claim.
\end{proof}

\subsection{Weak duality}

Before giving the proof of Theorem~\ref{thm:intro-existance} we show the weak duality of the Shannon-entropy regularized optimal transport primal~\eqref{Primal} and dual~\eqref{eq:dualproblem} problems.

\begin{lemma}[Weak duality]\label{weakduality}
Let $\eps>0$, $X,Y$ be Polish spaces, and 
$\mu\in\mathcal P(X)$ and $\nu\in\mathcal P(Y)$ be probability measures.
Assume that the Borel cost
$c:X\times Y\to\R\cup\{+\infty\}$
satisfies~\eqref{eq:cost-assumptions}. Then, for every $\gamma\in\Pi(\mu,\nu)$ and every
$(u,v)\in L^1(\mu)\times L^1(\nu)$, we have $D_\eps(u,v)\le P_\eps(\gamma)$. Consequently,
\[
\begin{aligned}
D_\eps[c,\mu,\nu]
&=
\sup_{(u,v)\in L^1(\mu)\times L^1(\nu)}
D_\eps(u,v)
\le
\inf_{\gamma\in\Pi(\mu,\nu)}P_\eps(\gamma)
=
\mathrm{OT}_\eps[c,\mu,\nu].
\end{aligned}
\]
\end{lemma}

\begin{proof}
If $D_\eps(u,v)=-\infty$ or $P_\eps(\gamma)=+\infty$,
the desired inequality is immediate.
We may therefore assume that both values are finite.
Then $\gamma\ll\mu\otimes\nu$, $c\in L^1(\gamma)$,
and the entropy and exponential terms are integrable.
Moreover, the marginal constraints imply that
$(x,y)\mapsto u(x)+v(y)$ belongs to $L^1(\gamma)$.
By abuse of notation, denote the Radon-Nikodyn derivative of $\gamma$ by $\gamma(x, y)$. By the Fenchel-Young inequality for $w \geq 0$ and $z \in \R$, $wz \leq (w\ln(w) - w + 1) + (e^{z} - 1)$.

For fixed $\gamma \in \Pi(\mu, \nu)$, $(u, v) \in L^1(\mu)\times L^1(\nu)$ and fixed $(x, y) \in X\times Y$, choose $w = \gamma(x, y)$ and $z = \frac{u(x) + v(y) - c(x, y) }{\eps}$. Then using the pointwise bound, integrating with respect to $\mu \otimes \nu$,
$$
\int_{X\times Y} \frac{u(x) + v(y) - c(x, y) }{\eps}d\gamma \leq \mathrm{KL}(\gamma||\mu\otimes\nu) + \int_{X\times Y} \exp\left( \frac{u(x) + v(y) - c(x, y) }{\eps} \right) - 1 \,d\mu d\nu.
$$
Since $c\geq \phi(x) + \psi(y)$, for $\gamma \in \Pi(\mu, \nu)$ we have $\int c\, d\gamma \geq \int \phi(x) d\mu + \int\psi\, d\nu > - \infty$ and it is clear $e^z - 1 \geq -1$. Thus our assumptions ensure all terms are finite. After rearranging and multiplying by $\eps > 0$,
$$
\int_X u\, d\mu + \int_Y v\, d\nu - \eps  \int \exp\left( \frac{u(x) + v(y) - c(x, y) }{\eps} \right) - 1 \,d\mu d\nu \leq \int c\, d\gamma + \eps\mathrm{KL}(\gamma||\mu\otimes\nu).
$$
\end{proof}

\subsection{Proof of Theorem \ref{thm:intro-existance}}

\begin{proof}[Proof of Theorem \ref{thm:intro-existance}]

Consider the sequences from Definition~\ref{Def:MaximisingSequence} normalised such that $\int v_n \, d\nu = 0$. By lemma \ref{Dual:LocalWeakCompactness} for each $m \in \N$ there exists sets $E_m\subseteq X$ and $F_m \subseteq Y$ and functions $f, U \in L^1(\mu)$, $g, V \in L^1(\nu)$ such that: $E_m \subseteq E_{m+1}$, $F_m \subseteq F_{m+1}$; $\mu(E_m), \nu(F_m) \uparrow 1$; for each $m \in \N$, $u_n \rightharpoonup f$ on $L^1(E_m, \mu)$ and $v_n \rightharpoonup g$ on $L^1(F_m, \nu)$; and $u_n \leq U$, $f \leq U$, $v_n \leq V$, $g \leq V$. Further by lemma \ref{Dual:LocalWeakUpperSemicontinuity}, $D_\eps$ is upper semicontinuous for sequences with these properties, thus,
$$
D_\eps(f, g) \geq \limsup_n D_\eps(u_n, v_n) = \sup_{(u,v) \in L^1(\mu)\times L^1(\nu)} D_\eps(u,v).
$$
We conclude that $(f,g)$ is a pair of maximisers in the dual problem in $L^1(\mu) \times L^1(\nu)$ and we rename them $(u_\eps^*, v_\eps^*)$.

\end{proof}

\subsection{Proof of Theorem \ref{thm:intro-attainment}}

\begin{proof}[Proof of Theorem \ref{thm:intro-attainment}]
The proof follows the same strategy in~\cite{DMaGer19} and we report here for completeness. We show $1\implies 2 \implies 3\implies 4 \implies 1$. 

($1\implies 2$) Let $(u^*_\eps, v^*_\eps)$ be maximisers of $D_\eps[c, \mu, \nu]$. By lemma \ref{cepsTransformExistanceUniqueness} we have,
$$
D_\eps(u^*_\eps, v^*_\eps) \leq D_\eps(u^*_\eps, \big( u^*_\eps\big)^{(c, \eps)}) \leq D_\eps(u^*_\eps, v^*_\eps).
$$
It follows that $D_\eps(u^*_\eps, v^*_\eps) = D_\eps(u^*_\eps, \big( u^*_\eps\big)^{(c, \eps)})$. As $\big( u^*_\eps\big)^{(c, \eps)}$ is the unique maximiser of $D_\eps(u_\eps^*, \, \cdot)$ in $L^1(\nu)$, we conclude $v^* = \big( u^*_\eps\big)^{(c, \eps)}$. The result that $u^* = \big( v^*_\eps\big)^{(c, \eps)}$ follows identically.

($2 \implies 3$) If $v^* = \big( u^*_\eps\big)^{(c, \eps)}$ then, 
$$
\int_X \exp\left(\frac{u_\eps^*+v_\eps^*- c}{\eps} \right)d\mu = \exp\left(\frac{v^*_\eps(y) -  \big( u^*_\eps\big)^{(c, \eps)}(y)}{\eps} \right) = 1.
$$
thus $\gamma^*$ has $Y$ marginal $\nu$. Similarly $\gamma^*$ has $X$ marginal $\mu$ and so $\gamma^* \in \Pi(\mu, \nu)$.

($3 \implies 4$) If $\gamma^* \in \Pi(\mu, \nu)$ it is admissible in the primal. We rewrite the primal formulation to avoid issues of cancelling infinities. For $\gamma \in \Pi(\mu, \nu)$,
$$
P_\eps(\gamma) = \eps\mathrm{KL}\left( \gamma \vert \vert\exp\left( \frac{-c}{\eps} \right)\mu\otimes\nu \right).
$$
A simple calculation verifies this agrees with the formulation in \eqref{Primal} with no technical difficulties since $c \geq \phi(x) + \psi(y)$ meaning the summations are only of quantities that may be positively infinite. With this new representation, we verify the value of the primal at $\gamma^*$,
$$
P_\eps(\gamma^*) = \eps\int \ln\left(\exp\left(\frac{u_\eps^*(x) + v_\eps^*(y)}{\eps} \right)\right) d\gamma^* = \int u_\eps^*(x) + v_\eps^*(y) d\gamma^* = D_\eps(u^*, v^*).
$$
By weak duality (lemma \ref{weakduality}),
$$
\mathrm{OT}_\eps[c, \mu, \nu] \leq P_\eps(\gamma^*) = D_\eps(u^*_\eps, v^*_\eps) \leq \mathrm{OT}_\eps[c, \mu, \nu] 
$$
we obtain the required result.

($4\implies 1$) By weak duality, for any $(u, v) \in L^1(\mu) \times L^1(\nu)$,
$$
D_\eps(u, v) \leq \mathrm{OT}_\eps[c, \mu, \nu] = D_\eps(u^*_\eps, v^*_\eps).
$$
We conclude $(u^*_\eps, v^*_\eps)$ are maximiser in \eqref{eq:dualproblem}

\end{proof}

\subsection{Proof of Theorem \ref{thm:intro-maximizing}}

The next result provides stability of arbitrary maximising sequences of the dual problem, not just those of Definition~\ref{Def:MaximisingSequence}.

\begin{lemma}\label{lemma:AttainmentGapDivergence} Let $X$ and $Y$ be Polish spaces, $\mu \in \mathcal{P}(X)$ and $\nu \in \mathcal{P}(Y)$ be probability measures, 
$c:X\times Y \rightarrow \R$ be a cost function  satisfying \eqref{eq:cost-assumptions}. Let $(u^*, v^*) \in L^1(\mu) \times L^1(\nu)$ be a maximiser of the dual problem~\eqref{eq:dualproblem} and $\gamma^*$ a minimizer of the primal problem~\eqref{Primal}. Then for $(u, v) \in L^1(\mu) \times L^1(\nu)$ satisfying
$D_\eps(u,v)>-\infty$, we have
\begin{equation}
D_\eps(u^*, v^*) - D_\eps(u, v) = \eps \mathrm{KL}\left( \gamma^* \vert\vert\, \gamma\right),
\end{equation}
with $\gamma = \exp\left( \frac{u+v - c}{\eps} \right)\mu\otimes\nu$. 
\end{lemma}

Notice that $D_\eps(u, v)>-\infty$ if and only if $\gamma$ is a finite measure.

\begin{proof}
By direct computation,
$$
\eps\ln\left(\frac{d\gamma^*}{d\gamma}(x, y)\right) = u^*(x) - u(x) + v^*(y) - v(y).
$$
Further, since $\gamma \ll \gamma^*$ and $\gamma^* \ll \gamma$, we may rewrite the Kullback-Leibler as,
$$
 \mathrm{KL}\left( \gamma^* \vert\vert\, \gamma\right) = \int_{X\times Y} \ln\left(\frac{d\gamma^*}{d\gamma}\right) + \frac{d\gamma}{d\gamma^*} - 1 \,d\gamma^* = \int_{X\times Y} \ln\left(\frac{d\gamma^*}{d\gamma}\right)d\gamma^* + \gamma(X\times Y) - \gamma^*(X\times Y).
$$
For every $(u,v)\in L^1(\mu)\times L^1(\nu)$ satisfying
$D_\eps(u, v)>-\infty$, one has
\begin{align*}
\frac{D_\eps(u^*, v^*) - D_\eps(u, v)}{\eps} &= \int_{X\times Y}\frac{ u^* - u_n + v^* - v_n}{\eps}\,d\gamma^* +\gamma_n(X\times Y) - \gamma^*(X\times Y) \\
&= \mathrm{KL}\left( \gamma^* \vert\vert\, \gamma_n\right)
\end{align*}
\end{proof}
Finally, we give a proof of Theorem~\ref{thm:intro-maximizing}.
\begin{proof}[Proof of Theorem \ref{thm:intro-maximizing}:]
Fix $\eps>0$. For $(u_n, v_n) \in L^1(\mu) \times L^1(\nu)$ identify the associated Gibbs measure as $\gamma_n = \exp\left( \frac{u_n + v_n - c}{\eps} \right)\mu\otimes\nu$. By lemma \ref{lemma:AttainmentGapDivergence}, 
$$
\lim_{n\to+\infty} \frac{D_\eps(u^*, v^*) - D_\eps(u_n, v_n)}{\eps} = \lim_{n\to+\infty} \mathrm{KL}(\gamma^*\,\vert\vert \gamma_n)=0
$$
and so $\gamma_n \rightarrow \gamma^*$ in relative entropy.

Let $M_n:=\gamma_n(X\times Y)$, $\Bar{\gamma}_n:=\frac{\gamma_n}{M_n}$. Then $\Bar\gamma_n$ is a probability measure and the decomposition
\[
\mathrm{KL}(\gamma^*\Vert\gamma_n)
=
\mathrm{KL}(\gamma^*\Vert\bar\gamma_n)
+M_n-1-\ln M_n.
\]
shows that $M_n\to 1$ when $n\to+\infty$. The replacement of $u_n$ by $u_n-\eps\ln M_n$ leaves the normalization of $v_n$ unchanged. Moreover, $(u_n, v_n) \rightarrow (u^*, v^*)$ in $L^1(\mu)\times L^1(\nu)$ if and only if $(u_n - \eps\ln M_n , v_n) \rightarrow (u^*, v^*)$, thus we may assume $\gamma_n(X\times Y) = 1$ and they are probability measures. We note that as probability measures, Pinsker's inequality yields $\Vert \gamma_n - \gamma\Vert_{L^1(\mu\otimes\nu)}\to 0$ alternatively $\mathrm{TV}(\gamma_n, \gamma) \rightarrow 0$. We conclude that also $\mathrm{TV}(\mu_n, \mu), \mathrm{TV}(\nu_n, \nu) \rightarrow 0$ as these are dominated by the Total Variation distance of the couplings.

Denote by $\mu_n$ and $\nu_n$ be the marginals of $\gamma_n$, respectively, over the spaces $X$ and $Y$. By Jensen's inequality,
$$
\mathrm{KL}(\mu\, \vert\vert \, \mu_n),\mathrm{KL}(\nu\, \vert\vert \, \nu_n) \leq \mathrm{KL}(\gamma^*\, \vert\vert \, \gamma_n) \rightarrow 0.
$$
The Radon-Nikodym derivative of $\mu_n$ with respect to $\mu$ and $\nu_n$ with respect to $\nu$ are
\[
\frac{d\mu_n}{d\mu}(x) = \int_{Y} \exp\left(\frac{u_n(x) + v_n(y) - c(x, y)}{\eps}\right)d\nu(y) = \exp\left( \frac{u_n(x) - v_n^{(c, \eps)}(x)}{\eps} \right),
\]
\[
\frac{d\nu_n}{d\nu}(y) = \int_{X} \exp\left(\frac{u_n(x) + v_n(y) - c(x, y)}{\eps}\right)d\mu(x) = \exp\left( \frac{v_n(y) - u_n^{(c, \eps)}(y)}{\eps} \right).
\]
For a positive density $a$ of a probability measure with respect to another probability measure,
the pointwise estimate $\vert \ln a\vert \leq (a-1-\ln a) + \vert a-1\vert$ implies
\[
\Vert u_n-v_n^{(c, \eps)}\Vert_{L^1(\mu)}\leq \eps\left(\mathrm{KL}(\mu\, \vert\vert \, \mu_n)+2\mathrm{TV}(\mu,\mu_n)\right)\to 0,
\]
\[
\Vert v_n-u_n^{(c, \eps)}\Vert_{L^1(\nu)}\leq \eps\left(\mathrm{KL}(\nu\, \vert\vert \, \nu_n)+2\mathrm{TV}(\nu,\nu_n)\right)\to 0.
\]
The integrability assumptions and Jensen's inequality give
\[
v_n^{(c,\varepsilon)}(x)
\leq c_\nu(x)-\int_Y v_n\,d\nu
= c_\nu(x)
\quad \mu\text{-a.e.}, \text{ and } \quad u_n^{(c,\varepsilon)}(y)
\leq c_\mu(y)-\int_X u_n\,d\mu
\quad \nu\text{-a.e.}
\]
Since $\gamma_n$ has mass one and
$\int_Y v_n\,d\nu=\int_Y v^\ast\,d\nu=0$, we have
\[
\int_X u_n\,d\mu
= D_\varepsilon(u_n,v_n)
\longrightarrow
D_\varepsilon(u^\ast,v^\ast)
= \int_X u^\ast\,d\mu.
\]
Thus, for all sufficiently large $n$, $u_n^{(c,\varepsilon)}
\leq c_\mu-D_\varepsilon(u^\ast,v^\ast)+1$, 
$\nu$-a.e.

We note that that equivalently, since $\mathrm{KL}(\gamma^*||\gamma_n) \rightarrow 0$ and $\frac{d\gamma^*}{d\gamma_n} = u^* +v^* - u_n - v_n$ that,
$$
\int_{X\times Y} |u^* + v^* - u_n - v_n | \, d\gamma^* \leq \left(\mathrm{KL}(\gamma^*\, \vert\vert \, \gamma_n)+2\mathrm{TV}(\gamma^*,\gamma_n)\right)\to 0.
$$

Now, we prove strong convergence of the potentials in the space $L^1(\mu) \times L^1(\nu)$. Let $\{(u_n,v_n)\}_{n\in\N}$ be an arbitrary subsequence, we extract a further subsequence (not relabelled)
such that $u_n(x)+v_n(y)\longrightarrow u^*(x)+v^*$ $\gamma^*$-almost everywhere. Since $\mu\otimes \nu \ll \gamma^* $, along this subsequence $u_n(x)+v_n(y)\longrightarrow u^*(x)+v^*$ $\mu\otimes\nu$-almost everywhere.

We take further refinements such that $u_n-v_n^{(c,\varepsilon)}\longrightarrow 0$ $\mu$-almost everywhere, and $v_n-u_n^{(c,\varepsilon)}\longrightarrow 0$ $\nu$-almost everywhere. We do not relabel this refinement.

Fubini's theorem provides a point $y_0\in Y$ such that $u_n(x)+v_n(y_0)
\longrightarrow
u^\ast(x)+v^\ast(y_0)$
for $\mu$-almost every $x\in X$. Setting $\lambda_n := v_n(y_0)-v^\ast(y_0)$, we obtain $u_n+\lambda_n \longrightarrow u^\ast$ $\mu$-almost everywhere. A second application of Fubini's theorem yields $v_n-\lambda_n \longrightarrow v^\ast$ $\nu$-a.e.

The sequence $(\lambda_n)_{n\in\N}$ is bounded. Indeed, if a subsequence
satisfied $\lambda_n\to-\infty$, then
$v_n^{(c,\varepsilon)}\to+\infty$ $\mu$-almost everywhere,
contradicting the bound
$v_n^{(c,\varepsilon)}\leq c_\nu<+\infty$
$\mu$-almost everywhere. Likewise, if a subsequence satisfied
$\lambda_n\to+\infty$, then
$u_n^{(c,\varepsilon)}\to+\infty$ $\nu$-almost everywhere,
contradicting its fixed integrable upper bound.
After passing to a further subsequence, we may therefore assume
that $\lambda_n\to\lambda\in\mathbb{R}$. It follows that
\[
v_n^{(c,\varepsilon)}
\longrightarrow u^\ast-\lambda
\quad \mu\text{-a.e.},
\qquad
u_n^{(c,\varepsilon)}
\longrightarrow v^\ast+\lambda
\quad \nu\text{-a.e.}
\]
Moreover, since the transform errors vanish in $L^1$, we have
\[
\int_X v_n^{(c,\varepsilon)}\,d\mu
\longrightarrow
\int_X u^\ast\,d\mu,
\qquad
\int_Y u_n^{(c,\varepsilon)}\,d\nu
\longrightarrow 0.
\]
Fatou's lemma applied to the nonnegative functions
$c_\nu-v_n^{(c,\varepsilon)}$ yields
$$
\int_{X}u^*\, d\mu = \limsup_n \int_{X} v_n^{c, \eps} \,d\mu \leq \int_X \limsup_n v_n^{c, \eps} \,d\mu =  \int_{X}u^*\, d\mu - \lambda
$$
We conclude that $\lambda\leq 0$. Conversely, applying Fatou's lemma to $\bigl(c_\mu-D_\varepsilon(u^\ast,v^\ast)+1\bigr)
-u_n^{(c,\varepsilon)}$ in the same way yields $\lambda\geq 0$. Hence $\lambda=0$.

Finally, the nonnegative functions $c_\nu-v_n^{(c,\varepsilon)}$
converge $\mu$-almost everywhere to $c_\nu-u^\ast$, and their
integrals converge to the integral of the limit. Scheff\'e's lemma (see, e.g., \cite[Theorem~16.12]{Billingsley1995}),
therefore gives
\[
v_n^{(c,\varepsilon)} \longrightarrow u^\ast
\quad\text{strongly in }L^1(\mu).
\]
Applying the same argument to $\bigl(c_\mu-D_\varepsilon(u^\ast,v^\ast)+1\bigr)
-u_n^{(c,\varepsilon)}$, we obtain
\[
u_n^{(c,\varepsilon)} \longrightarrow v^\ast
\quad\text{strongly in }L^1(\nu).
\]
Since $\Vert u_n-v_n^{(c,\varepsilon)}\Vert_{L^1(\mu)}
+
\Vert v_n-u_n^{(c,\varepsilon)}\Vert_{L^1(\nu)}
\longrightarrow 0$, the required strong convergence holds along the extracted
subsequence. Every original subsequence admits such a further
subsequence; hence the entire normalized sequence converges
strongly. The conclusions concerning the Gibbs densities and
the entropy were established above.
\end{proof}

\subsection{$L^1$ continuity of the Schr\"odinger potentials $(u_\eps, v_\eps)$}
A powerful consequence of Theorem \ref{thm:intro-maximizing} is that under the assumptions of \eqref{eq:cost-assumptions} the optimal potentials are a strongly $L^1$ continuous curve of potentials in $L^1(\mu)\times L^1(\nu)$, provided a consistent normalisation is chosen.

\begin{corollary}\label{Cor:StrongL1cont}
Let $X$ and $Y$ be Polish spaces, $\mu \in \mathcal{P}(X)$ and $\nu \in \mathcal{P}(Y)$ be probability measures, 
$c:X\times Y \rightarrow \R$ be a cost function  satisfying \eqref{eq:cost-assumptions}. Let $\{(u_\eps, v_\eps)\}_{\eps>0}
$ be a family of maximisers of $D_\eps[c, \mu, \nu]$ such that $\int_Y v_\eps \, d\nu = 0$. For every sequence $(\eps_k)_{k\in\mathbb N}\subset]0,+\infty[$
converging to $\eps>0$, then $(u_{\eps_k}, v_{\eps_k}) \rightarrow (u_\eps, v_\eps)$ strongly in $L^1(\mu)\times L^1(\nu)$.
\end{corollary}
\begin{proof}
We use Theorem \ref{thm:intro-maximizing}. First, assume that the sequence $(\eps_k)_{k\in\N}$ is a non-decreasing sequence converging to $\eps$ from below. Then by Jensen's inequality,
$$
1 = \int_{X\times Y} \exp\left( \frac{u_{\eps_k} + v_{\eps_k} - c}{\eps_k} \right) d\mu d\nu \geq \left( \int_{X\times Y} \exp\left( \frac{u_{\eps_k} + v_{\eps_k}- c}{\eps} \right) d\mu d\nu \right)^{\frac{\eps}{\eps_k}}
$$
since $\frac{\eps}{\eps_k} \geq 1$. Thus, 
$$
\liminf_{k} \mathrm{D}_\eps(u_{\eps_k}, v_{\eps_k}) \geq \lim_{k} \mathrm{D}_{\eps_k}(u_{\eps_k}, v_{\eps_k}) = \mathrm{D}_\eps(u_\eps, v_\eps) \geq \limsup_k \mathrm{D}_\eps(u_{\eps_k}, v_{\eps_k}),
$$
where the equality is due to the continuity of $\eps \mapsto \mathrm{OT}_\eps(c, \mu, \nu) = D_\eps(u_\eps, v_\eps)$ and the finial inequality is trivial as $(u_\eps, v_\eps)$ are maximisers in $\mathrm{D}_\eps$. 

Now consider a non-increasing sequence of $\eps_k$, $\eps_k \downarrow \eps$ and consider the functions $(\Tilde{u}_{\eps_k}, \Tilde{v}_{\eps_k}) = (\frac{\eps}{\eps_k} u_{\eps_k} +(\frac{1}{\eps}- \frac{1}{\eps_k})\phi, \frac{\eps}{\eps_k}v_{\eps_k}  +(\frac{1}{\eps}- \frac{1}{\eps_k})\psi)$. Further normalise these new functions so that $\int_Y \Tilde{v}_k d\nu = 0$. 

Since $\frac{\eps}{\eps_k} \rightarrow 1$ as $\eps_k \downarrow \eps$ and $\frac{1}{\eps_k} - \frac{1}{\eps} \uparrow 0$,  it is sufficient to prove the strong convergence of $(\Tilde{u}_{\eps_k}, \Tilde{v}_{\eps_k})$, and so,
\begin{align*}
\int_{X\times Y} \exp\left( \frac{\Tilde{u}_{\eps_k} + \Tilde{v}_{\eps_k} - c}{\eps} \right) d\mu d\nu &= \int_{X\times Y} \exp\left( \frac{u_{\eps_k} + v_{\eps_k} - c}{\eps_k} + \left(\frac{1}{\eps_k} - \frac{1}{\eps}\right)(\phi + \psi - c) \right) d\mu d\nu \\
&\leq \int_{X\times Y} \exp\left( \frac{u_{\eps_k} + v_{\eps_k}-c}{\eps_k} \right) d\mu d\nu = 1,
\end{align*}
Where $\phi(x) + \psi(y) - c(x, y) \leq 0$ and $\frac{1}{\eps} - \frac{1}{\eps_k} \geq 0$
We once again use theorem \ref{thm:intro-maximizing} as,
$$
\lim_k D_\eps(\Tilde{u}_{\eps_k}, \Tilde{v}_{\eps_k}) \geq \lim_k\frac{\eps}{\eps_k} D_{\eps_k}(u_{\eps_k}, v_{\eps_k}) + \left(\frac{1}{\eps} - \frac{1}{\eps_k}\right)\left(\int_X \phi\, d\mu + \int_Y \psi\, d\nu \right) = D_\eps(u_\eps, v_\eps).
$$
\end{proof}

\section{Sinkhorn algorithm}\label{sec:Sinkhorn}

In this section we prove the convergence of Sinkhorn's Algorithm under the assumptions of \eqref{eq:cost-assumptions}.

\vspace{2mm}
\noindent
\emph{\textbf{Sinkhorn algorithm}.} Initialise the algorithm with $(u_0, v_0)\in L^1(\mu) \times L^1(\nu)$ such that $D_\eps(u_0, v_0) > -\infty$. For $n \geq 0$ we define,
\begin{equation}\label{SinkhornAlgorithm}
\begin{cases}
u_{n+1} = v_n^{(c, \eps)},\\
v_{n+1} = u_{n+1}^{(c, \eps)}.
\end{cases}
\end{equation}
At each step of the algorithm we consider the induced measure,
\begin{equation}\label{SinkhornGibbsMeasures}
\gamma_n = \exp \left(\frac{u_n(x) + v_n(y) - c(x,y)}{\eps} \right)\mu\otimes\nu.
\end{equation}
which by abuse of notation we also associate by $\gamma_n$ the Radon-Nikodym derivative of these measures with respect to $\mu \otimes \nu$.

\subsection{Convergence of Gibbs measures in $L^1(\mu\otimes\nu)$}

\begin{remark}\label{GreaterThenZero}
Under the assumptions of \eqref{eq:cost-assumptions} we may assume without loss of generality that $c(x, y) \geq 0$. Indeed, if $c\geq \psi+\phi$, set $(\Tilde{u}_n, \Tilde{v}_n) = (u_n -\phi, v_n - \psi)$ and $\Tilde{c} = c - \phi - \psi$. These fixed shifts preserve the Sinkhorn recursion and the Gibbs measures
$$
\Tilde{\gamma}_n = \exp\left( \frac{\Tilde{u}_n(x) + \Tilde{v}_n(y) - \Tilde{c}(x,y)}{\eps} \right)\mu\otimes\nu = \gamma_n.
$$
They also preserve convergence of differences of potentials to the correspondingly shifted limits.
\end{remark}

\begin{lemma}\label{SinkhornMeasuresConvergeWeakly}
Let $X$ and $Y$ be Polish spaces, $\mu \in \mathcal{P}(X)$ and $\nu \in \mathcal{P}(Y)$ be probability measures, 
$c:X\times Y \rightarrow \R\cup\lbrace +\infty\rbrace$ be a cost function  satisfying \eqref{eq:cost-assumptions}. Let $(\gamma_n)_{n\in\N}$ be the sequence of measure generated by Sinkhorn's algorithm as in \eqref{SinkhornGibbsMeasures}. Then $\gamma_n \rightharpoonup \gamma^*$ weakly in $L^1(\mu \otimes \nu)$ where $\gamma^*$ is the unique minimiser of \eqref{Primal}.
\end{lemma}
\begin{proof}
First we show that $\{\gamma_n\}_{n\in \N}$ is weakly precompact by proving uniform integrability. First, for $n \geq 1$, $\gamma_n$ defines a probability measure, $\sup_n ||\gamma_n||_{L^1(\mu\otimes\nu)} = 1 < \infty$. Write:
\[
A_n:=\int_Xu_n\,d\mu, \qquad \text{and} \qquad B_n:=\int_Yv_n\,d\nu.
\]
By Proposition~\ref{Dual:TransformProperties}(i),
\[
D_\eps(u_{n},v_n)\leq D_\eps(u_{n+1},v_n)\leq D_\eps(u_{n+1},v_{n+1})\leq D_\eps[c,\mu,\nu]<\infty.
\]
Thus the sequence $\lbrace D_\eps(u_{n},v_n)\rbrace_{n\in\N}$ increases to some finite $L\leq D_\eps[c,\mu,\nu]$, and both actual
half-step gains tend to zero. At this stage we do not identify $L$ with
$D_\eps[c,\mu,\nu]$.

For $n\geq1$, both $(u_n,v_n)$ and $(u_{n+1},v_n)$ have Gibbs mass one.
Consequently,
\[
\begin{aligned}
A_{n+1}-A_n&=D_\eps(u_{n+1},v_n)-D_\eps(u_{n},v_n)\geq0,\\
B_{n+1}-B_n&=D_\eps(u_{n+1},v_{n+1})-D_\eps(u_{n+1},v_n)\geq0.
\end{aligned}
\]
Since $A_n+B_n=D_\eps(u_{n},v_n)\leq D_\eps[c,\mu,\nu]$, both raw means converge finitely.
Moreover, $(u_1,v_0)$ and $(u_1,v_1)$ have mass one, so $B_1\geq B_0$.
Jensen's inequality therefore gives the fixed integrable upper bounds
\[
u_n\leq U:=c_\nu-B_0,\qquad
v_n\leq V:=c_\mu-A_1,\qquad n\geq1.
\]
Let $\mu_n,\nu_n$ be the marginals of $\gamma_n$. By construction,
$\nu_n=\nu$. Proposition~\ref{Dual:TransformProperties}(iv) gives
\begin{equation}\label{Sinkhorn:MarginalDensity}
\frac{d\mu_n}{d\mu}(x)
=\exp\left(\frac{u_n(x)-u_{n+1}(x)}{\eps}\right).
\end{equation}
In particular, $\ln (\frac{d\mu_n}{d\mu})\in L^1(\mu)$, and
\[
\eps\,\mathrm{KL}(\mu\Vert\mu_n)
=\int_X(u_{n+1}-u_n)\,d\mu
=D_\eps(u_{n+1},v_n)-D_\eps(u_{n},v_n)\longrightarrow0.
\]
Pinsker's inequality yields $\Vert\frac{d\mu_n}{d\mu}-1\Vert_{L^1(\mu)}\longrightarrow0$.



To prove uniform integrability, consider given $\lambda > 0$. Let $m \in \N$ be such that the complements of,
$$
G_m = \left\{ x \in X \, : \, U(x) \leq m \right\},\qquad 
H_m = \left\{y \in Y\, : \, V(y) \leq m \right\},
$$ 
have sufficiently small measure, namely $\mu(G^c_m), \nu(H^c_m) \leq \frac{\lambda}{8}$. This is possible as these compliments are the sup-level sets of $L^1$ functions and their measure vanishes as $m$ increases. By remark \ref{GreaterThenZero} $c \geq 0$ and  $u_n(x) \leq U(x)$ and $v_n(y) \leq V(y)$, on  $ G_m \times H_m$,
$$
\gamma_n = \exp\left(\frac{u_n(x) + v_n(y) - c(x, y)}{\eps}\right) \leq \exp\left(\frac{2m}{\eps} \right).
$$
Thus for any measurable $C \subseteq X \times Y$,
\[
\begin{aligned}
\int_C\gamma_n\,d\mu\,d\nu
&\leq
\int_{G_m^c\times Y}\gamma_n\,d\mu\,d\nu
+\int_{X\times H_m^c}\gamma_n\,d\mu\,d\nu
+\int_{C\cap(G_m\times H_m)}\gamma_n\,d\mu\,d\nu\\
&\leq
\mu_n(G_m^c)+\nu(H_m^c)
+(\mu\otimes\nu)(C)\exp\left(\frac{2m}{\eps}\right).
\end{aligned}
\]

Except for finitely many $n$, we have, $\mathrm{TV}(\nu_n, \nu) + \mathrm{TV}(\mu_n, \mu)  \leq \frac{\lambda}{8}$. Taking $\mu \otimes \nu(C) \leq \exp\left(-\frac{2m}{\eps} \right)\frac{\lambda}{2}$ we have $\int_C \gamma_n d\mu d\nu \leq \lambda$. We may further decrease this bound on $(\mu\otimes\nu)(C)$ to simultaneously control the finitely omitted family. As $\lambda > 0$ we arbitrary we conclude $\gamma_n$ are weakly precompact for the weak $L^1(\mu\otimes\nu)$ convergence by Dunford-Pettis.

This weak precompactness is equivalent to $\exp \left(\frac{u_n +v_n }{\eps} \right)$ being weakly precompact in $L^1(\exp\left( \frac{ -c}{\eps} \right)\mu \otimes \nu)$. Indeed, multiplication by $e^{-c/\eps}$ is an isometric isomorphism
from this weighted $L^1$ space onto $L^1(\mu\otimes\nu)$. Consider a limit point $\rho^* \in L^1(\exp\left( \frac{-c}{\eps} \right)\mu \otimes \nu)$ and a subsequence, not relabelled, converging to it.

Testing against indicators and using convergence of the marginals
shows that the measure
$\bar\gamma:=\rho^*e^{-c/\eps}\mu\otimes\nu$
belongs to $\Pi(\mu,\nu)$. By Theorem~\ref{thm:intro-attainment},
it suffices to show that
$\rho^*(x,y)=\exp((f(x)+g(y))/\eps)$ for
$f\in L^1(\mu)$ and $g\in L^1(\nu)$.


We first show that $\rho^*(x, y) = \theta(x) \lambda(y)$. On $G_m$ and $H_m$, $u_n  \leq m$ $v_n \leq m$ and thus $\exp\left(\frac{u_n}{\eps} \right)$ and $\exp\left(\frac{v_n }{\eps} \right)$ are of uniformly bounded norm in $L^\infty(G_m, \mu)$ and $L^\infty(H_m, \nu)$ respectively. It follows that their product has bounded norm in $L^\infty(G_m\times H_m, \exp\left(\frac{-c}{\eps}\right)\mu\otimes \nu)$.

The relevant $L^1$ spaces are separable because the underlying spaces
are Polish and the measures are finite Borel measures. Banach--Alaoglu
and a common diagonal extraction therefore give, for every $m$,
\[
e^{u_n/\eps}\rightharpoonup^*\theta_m
\quad\hbox{in }L^\infty(G_m,\mu),\qquad
e^{v_n/\eps}\rightharpoonup^*\lambda_m
\quad\hbox{in }L^\infty(H_m,\nu),
\]
and $e^{(u_n+v_n)/\eps}\rightharpoonup^*\rho_m
\quad\hbox{in }L^\infty(G_m\times H_m,e^{-c/\eps}\mu\otimes\nu)$.

All three convergences, for every $m$, hold along the same subsequence.
Testing the weak and weak-star limits against indicators gives
$\rho_m=\rho^*$ on $G_m\times H_m$.


Since $e^{c/\eps}\in L^1(e^{-c/\eps}\mu\otimes\nu)$, for measurable
$C_m\subseteq G_m$ and $D_m\subseteq H_m$ we obtain
\[
\begin{aligned}
\int_{C_m\times D_m}\rho^*\,d\mu\,d\nu
&=\lim_n\int_{C_m\times D_m}
e^{(u_n+v_n)/\eps}e^{c/\eps}
\,d(e^{-c/\eps}\mu\otimes\nu)\\
&=\lim_n
\left(\int_{C_m}e^{u_n/\eps}\,d\mu\right)
\left(\int_{D_m}e^{v_n/\eps}\,d\nu\right)\\
&=\left(\int_{C_m}\theta_m\,d\mu\right)
\left(\int_{D_m}\lambda_m\,d\nu\right).
\end{aligned}
\]

As the integrals agree on a generating family of rectangles,
$\rho^*=\theta_m\lambda_m$ almost everywhere on $G_m\times H_m$.

The restrictions of $\theta_{m+1}$ and $\lambda_{m+1}$ to the smaller
sets agree with $\theta_m$ and $\lambda_m$, by uniqueness of the
weak-star limits along this common subsequence. They therefore define
measurable factors $\theta,\lambda$ on the unions of these sets.

Since $\bigcup_mG_m$ and $\bigcup_mH_m$ have full measure, $\rho^*(x,y)=\theta(x)\lambda(y)$ $\mu\otimes\nu$-almost everywhere.

The factors are finite almost everywhere by their local upper bounds.
They are also strictly positive almost everywhere: if, for example,
$\mu(\{\theta=0\})>0$, then
$\bar\gamma(\{\theta=0\}\times Y)=0$ contradicts the first marginal
$\mu$. The same argument applies to $\lambda$.
The inherited pointwise bounds give
\[
\theta(x)\leq e^{U(x)/\eps},\qquad
\lambda(y)\leq e^{V(y)/\eps}.
\]
Thus $f=\eps\ln\theta$ and $g=\eps\ln\lambda$ are bounded above
by integrable functions.



The function $z\mapsto z-1-\ln z$, extended by $+\infty$ at $z=0$,
is nonnegative, convex, and lower semicontinuous. We conclude that the functional $F(z) = \int_Z \ln(z) d\pi $ is upper semi continuous for the weak convergence on nonnegative $L^1(Z, \pi)$ functions.

Writing also $\bar\gamma$ for the limiting density, and using that
$\gamma_n$ and $\bar\gamma$ have mass one, we obtain
\[
\begin{aligned}
\int_{X\times Y}\ln\bar\gamma\,d\mu\,d\nu
&\geq\limsup_n\int_{X\times Y}\ln\gamma_n\,d\mu\,d\nu\\
&=\frac{L-\int_{X\times Y}c\,d\mu\,d\nu}{\eps}>-\infty.
\end{aligned}
\]
Here $L=\lim_n D_\eps(u_n,v_n)$, whose equality with $D_\eps[c, \mu, \nu]$ has not been assumed.
Since $(\ln\bar\gamma)_+\leq\bar\gamma$, it follows that
$\ln\bar\gamma\in L^1(\mu\otimes\nu)$. Hence
\[
f(x)+g(y)=\eps\ln\bar\gamma(x,y)+c(x,y)
\in L^1(\mu\otimes\nu).
\]
Fubini's theorem gives $f\in L^1(\mu)$ and $g\in L^1(\nu)$.
Theorem~\ref{thm:intro-attainment} now identifies $(f,g)$ as an
optimal pair and $\bar\gamma$ as the unique optimal coupling $\gamma^*$.
Every weak accumulation point is therefore $\gamma^*$; relative weak
compactness yields weak convergence of the entire density sequence.

\end{proof}

\begin{lemma}\label{Sinkhorn:SubsequentialLimsup}
Let $X$ and $Y$ be Polish spaces, $\mu \in \mathcal{P}(X)$ and $\nu \in \mathcal{P}(Y)$ be probability measures, 
$c:X\times Y \rightarrow \R$ be a cost function  satisfying \eqref{eq:cost-assumptions}. Every subsequence of the Sinkhorn iterates admits a further
subsequence, not relabelled, and an optimal pair
$(u_\eps^*,v_\eps^*)$ obtained from the common factor limits in the
preceding proof, such that,
$$
\limsup_n u_n(x) \leq u_\eps^*(x) \, \quad \mu-\text{a.e.}, \;\;\; \limsup_n v_n(y) \leq v_\eps^*(y) \, \quad \nu-\text{a.e.}
$$
\end{lemma}

\begin{proof}
We prove the assertion for $u_n$. By doing the common extraction in the proof of
Lemma~\ref{SinkhornMeasuresConvergeWeakly}, since $\Vert\frac{d\mu_n}{d\mu}-1\Vert_{L^1(\mu)}\longrightarrow0$, after a further extraction
we also have $\frac{d\mu_n}{d\mu}\to1$ $\mu$-almost everywhere. Consequently,
\begin{equation}\label{Sinkhorn:AdjacentIterates}
u_n-u_{n+1}=\eps\ln \frac{d\mu_n}{d\mu}\longrightarrow0
\quad\mu\text{-almost everywhere}.
\end{equation}

For each fixed $m \in \N$, we then have $\exp\left(\frac{v_n}{\eps} \right) \rightharpoonup^* \exp\left(\frac{v_\eps^*}{\eps} \right)$ in $L^\infty(H_m, \nu)$. By the definition of the ($\eps$, c)-transform,
$$
u_{n+1} = -\eps \ln\left(\int_Y \exp \left(\frac{v_n - c}{\eps} \right)d\nu \right) \leq -\eps \ln\left(\int_{H_m} \exp \left(\frac{v_n - c}{\eps} \right)d\nu \right).
$$ 
Since $c\geq0$, the function
$1_{H_m}e^{-c(x,\cdot)/\eps}$ belongs to $L^1(\nu)$. Thus
$$
\lim_n \int_{H_m} \exp \left(\frac{v_n - c}{\eps} \right)d\nu = \int_{H_m} \exp \left(\frac{v_\eps^* - c}{\eps} \right)d\nu
$$
Thus for each $m \in N$ with $\nu(H_m)>0$, we have
\begin{align*}
\limsup_n u_{n+1}(x) &\leq \limsup-\eps \ln\left(\int_{H_m} \exp \left(\frac{v_n - c}{\eps} \right)d\nu \right) \\
&= -\eps \ln\left(\lim_n\int_{H_m} \exp \left(\frac{v_n - c}{\eps} \right)d\nu \right) =  -\eps \ln\left(\int_{H_m} \exp \left(\frac{v_\eps^* - c}{\eps} \right)d\nu \right)
\end{align*}
As $H_m$ increases to a set of full measure, monotone convergence gives
\begin{align*}
\limsup_n u_{n+1}(x) &\leq \inf_m -\eps \ln\left(\int_{B_m} \exp \left(\frac{u_\eps^* - c}{\eps} \right)d\nu \right)\\
&= -\eps \ln\left(\sup_m\int_{B_m} \exp \left(\frac{u_\eps^* - c}{\eps} \right)d\nu \right) \\
& = -\eps \ln\left(\int_{Y} \exp \left(\frac{u_\eps^* - c}{\eps} \right)d\nu \right) =u^*_{\eps}(x), \quad \mu-\text{ a.e.}
\end{align*}
Equation~\eqref{Sinkhorn:AdjacentIterates} transfers this estimate to
$u_n$. The assertion for $v_n$ follows in the same way from the exact
identity $v_n=u_n^{(c,\eps)}$, the local weak-star convergence of
$e^{u_n/\eps}$ on $G_m$, and $(u_\eps^*)^{(c,\eps)}=v_\eps^*$.
\end{proof}

\begin{remark}
Notice that the optimal pair in this statement is chosen in the gauge of
those factor limits; it is not prescribed independently of the
extracted subsequence.
\end{remark}

\begin{proposition}\label{L1ConvergenceOfSinkhornMeasures}
Let $X$ and $Y$ be Polish spaces, $\mu \in \mathcal{P}(X)$ and $\nu \in \mathcal{P}(Y)$ be probability measures, 
$c:X\times Y \rightarrow \R$ be a cost function  satisfying \eqref{eq:cost-assumptions}. Then
$\gamma_n\to\gamma^*$ strongly in $L^1(\mu\otimes\nu)$.

\end{proposition}
\begin{proof}
Start from an arbitrary subsequence $(u_n,v_n)_{n\in\N}$. By
Lemma~\ref{Sinkhorn:SubsequentialLimsup}, extract a further subsequence,
not relabelled, and its matching optimal pair $(u_\eps^*,v_\eps^*)$.
All limits in the following calculation are taken along this common subsequence. For fixed $m \in \N$ $\exp\left( \frac{u_n}{\eps} \right) \in L^\infty(G_m, \mu)$ and $\exp\left( \frac{v_n}{\eps} \right) \in L^\infty(H_m, \nu)$, the same holds for their local weak-star $L^1$ limits $\exp\left( \frac{u_\eps^*}{\eps} \right)$, $\exp\left( \frac{v_\eps^*}{\eps} \right)$. Put $\rho_n=e^{(u_n+v_n)/\eps}$ and
$\rho_\eps^*=e^{(u_\eps^*+v_\eps^*)/\eps}$, and write $\|\cdot\|_{p,m}$ for the $L^p$ norm on this weighted restricted space. We have
\[
\begin{aligned}
\|\rho_n-\rho_\eps^*\|_{2,m}^2
&=\int_{G_m\times H_m}
\left|e^{(u_n+v_n)/\eps}
-e^{(u_\eps^*+v_\eps^*)/\eps}\right|^2
e^{-c/\eps}\,d\mu\,d\nu\\
&=\int_{G_m\times H_m}
\left(
e^{2(u_n+v_n)/\eps}
-2e^{(u_n+v_n+u_\eps^*+v_\eps^*)/\eps}
+e^{2(u_\eps^*+v_\eps^*)/\eps}
\right)e^{-c/\eps}\,d\mu d\nu.
\end{aligned}
\]
Taking the limit in the mixed term by weak convergence gives
$$
\lim_n \int_{G_m \times H_m} e^{\left(\frac{u_n + v_n +u^*_\eps +v^*_\eps}{\eps}\right)}e^{-\frac{c}{\eps}}d\mu d\nu = \int_{G_m\times H_m} e^{\left( \frac{2u_\eps^* + 2u_\eps^*}{\eps} \right)}e^{-\frac{c}{\eps}}d\mu d\nu
$$
Indeed, the limiting factor product is bounded on $G_m\times H_m$,
so it is an admissible test for weak $L^1$ convergence in the weighted
space. 

The pointwise limsup estimates of
Lemma~\ref{Sinkhorn:SubsequentialLimsup} and the bound
$e^{2(u_n+v_n)/\eps}\leq e^{4m/\eps}$ on $G_m\times H_m$
allow us to apply reverse Fatou's lemma with respect to the finite
measure $e^{-c/\eps}\mu\otimes\nu$. We obtain
$$
\limsup_n \int_{G_m \times H_m} \exp\left( \frac{2u_n + 2v_n - c}{\eps}\right) d\mu d\nu \leq \int_{G_m \times H_m} \exp\left( \frac{2u_\eps^* + 2v_\eps^* - c}{\eps}\right) d\mu d\nu.
$$
After summing these terms we see $\limsup_n \|\rho_n-\rho_\eps^*\|_{2,m}^2\leq 0$. Since $\liminf_n\|\rho_n-\rho_\eps^*\|_{2,m}^2 \geq 0$ by positivity, we conclude that for each $m \in \N$, $\lim_{n\rightarrow \infty} \|\rho_n-\rho_\eps^*\|_{2,m}^2 = 0$. Since $\exp\left(\frac{-c}{\eps}\right)\mu \otimes \nu$ is a finite measure, Cauchy-Schwartz yields,
$$
\lim_{n\rightarrow \infty} \int_{G_m \times H_m} |\gamma_n - \gamma^*| d\mu d\nu = \lim_{n\rightarrow\infty} \int_{G_m \times H_m} \left|\exp\left(\frac{u_n + v_n}{\eps} \right) - \exp\left(\frac{ f + g}{\eps} \right) \right| \exp\left( \frac{-c}{\eps} \right)\mu\otimes \nu = 0.
$$
Finally, we consider the whole space.
\[
\begin{aligned}
\int_{X\times Y}|\gamma_n-\gamma^*|\,d\mu\,d\nu
&\leq\|\rho_n-\rho_\eps^*\|_{1,m}+\mu_n(G_m^c)+\mu(G_m^c)+2\nu(H_m^c).
\end{aligned}
\]
Thus, for every $m$,
\[
\limsup_n\int_{X\times Y}|\gamma_n-\gamma^*|\,d\mu\,d\nu
\leq2\mu(G_m^c)+2\nu(H_m^c).
\]
Letting $m\to\infty$ proves strong convergence along the extracted
subsequence. Since every original subsequence admits such a further
subsequence, the entire sequence converges strongly in
$L^1(\mu\otimes\nu)$.

\end{proof}

\begin{corollary}\label{PointwiseConvergentSubsequence}
Given $\{(u_n,v_n)\}_{n\geq1}$ output by the Sinkhorn algorithm,
every subsequence admits a further subsequence such that
$u_n(x)+v_n(y)$ converges to
$u_\eps^*(x)+v_\eps^*(y)$
pointwise $\mu\otimes\nu$-almost everywhere, where
$(u_\eps^*,v_\eps^*)$ is an optimal pair for the dual problem~\eqref{eq:dualproblem}.
\end{corollary}
\begin{proof}
By $L^1$ convergence, every subsequence of $\gamma_n$ admits a further
subsequence converging pointwise almost everywhere to $\gamma^*$.
The optimal Gibbs density is strictly positive almost everywhere.
Continuity of the logarithm at this positive limit therefore gives
\[
u_n(x)+v_n(y)
=c(x,y)+\eps\ln\gamma_n(x,y)
\longrightarrow
c(x,y)+\eps\ln\gamma^*(x,y)
=u_\eps^*(x)+v_\eps^*(y)
\]
almost everywhere along that subsequence.
\end{proof}

\begin{remark}
The $L^1(\mu \otimes \nu)$ convergence of the Radon-Nikdoyn derivatives of $\gamma^n$ to that of $\gamma^*$ is a sufficient conditions for $\mathrm{TV}(\gamma^n, \gamma^*) \rightarrow 0$, thus the measures produced by the Sinkhorn algorithm converge to the optimal measure in total variation.
\end{remark}

\subsection{Proof of Theorem \ref{cor:intro-sinkhorn}}\label{Section:SinkhornAlgorithm}

Theorem \ref{thm:intro-maximizing} provides stability of maximising sequence of the dual problem~\eqref{eq:dualproblem}. Thus, for strong $L^1$ convergence of the potentials in Sinkhorn's algorithm, it is sufficient to show
$$
\lim_n \int_X u_n \, d\mu + \int_Y v_n \, d\nu = \int_X u^*_\eps \,d\mu + \int_Y v_\eps^* \, d\nu.
$$
Our method for this proof relies on the monotonicity enjoyed by Sinkhorn potentials and the pointwise convergence, up to shifts by constants, along subsequences of $(u_n, v_n)$. We retain the raw iterates throughout the argument identifying their
mean limits. The limiting optimal pair will be chosen in the fixed
normalization selected by this iteration.

\begin{proposition}[Monotonicity in Sinkhorn's Algorithm]\label{prop:MonotonicityOfItterates}
Given $(u_1, v_1), (u_2, v_2) \in L^1(\mu)\times L^1(\nu)$ with $D_\eps(u_1, v_1),D_\eps(u_2, v_2) > -\infty$ and $u_1 \leq u_2$ $\mu-$almost everywhere. Then, the following hold
\begin{enumerate}
\item[(i)] $u_1^{(c, \eps)} \geq u_2^{(c, \eps)}$ $\nu$-almost everywhere
\item[(ii)] Initialize the two comparison trajectories at the
completed pairs $u_0^i:=u_i$, $v_0^i:=(u_i)^{(c,\varepsilon)}$,
$i=1,2$, and then apply~\eqref{SinkhornAlgorithm} for $n\geq0$.
Then, for every $n\geq0$,
\[
u_n^1\leq u_n^2\quad\mu\text{-a.e.},
\qquad v_n^1\geq v_n^2\quad\nu\text{-a.e.}
\]
\end{enumerate}
\begin{proof}
Since the exponential is an increasing function, $u_1\leq u_2$ implies
$$
\int_{X} \exp\left(\frac{u_1 - c}{\eps} \right) d\mu \leq \int_{X} \exp\left(\frac{u_2 - c}{\eps} \right) d\mu.
$$
As $-\ln$ is a decreasing function, part $(i)$ follows. Part $(ii)$ follows by induction, starting from $v_0^1\geq v_0^2$. We also use the
translation identity $(f+s)^{(c,\varepsilon)}=f^{(c,\varepsilon)}-s$;
thus the double transform preserves order and commutes with constants.
\end{proof}

\end{proposition}

\begin{lemma}\label{IntegralsConverge}
Let $X$ and $Y$ be Polish spaces, $\mu \in \mathcal{P}(X)$ and $\nu \in \mathcal{P}(Y)$ be probability measures, 
$c:X\times Y \rightarrow \R\cup\lbrace +\infty\rbrace$ be a cost function  satisfying \eqref{eq:cost-assumptions}.  Consider $(u_n, v_n)_{n\in\N}$ the Sinkhorn iterates in~\eqref{SinkhornAlgorithm}. There is an optimal pair $(\bar{u},\bar{v})$, in a normalized determined by the initialization, such that
$$
\lim_{n\to+\infty} \int_X u_n \, d\mu \rightarrow \int_X \bar{u}\, d\mu , \;\;\;\ \lim_{n\to+\infty} \int_Y v_n \, d\nu \rightarrow \int_Y \bar{v}\, d\nu.
$$
\end{lemma}
\begin{proof}
Let $(u_n, v_n)_{n\in\N}$ be Sinkhorn iterates in~\eqref{SinkhornAlgorithm}. 
As shown above, the means
\[
A_n:=\int_Xu_n\,d\mu\uparrow A\in\mathbb R,
\qquad
B_n:=\int_Yv_n\,d\nu\uparrow B\in\mathbb R
\]
for $n\geq1$, and there are fixed upper envelopes $u_n\leq U\in L^1(\mu)$ and $v_n\leq V\in L^1(\nu)$.
By Corollary~\ref{PointwiseConvergentSubsequence}, select a common
subsequence $(n_k)$ such that
\[
u_{n_k}(x)+v_{n_k}(y)\longrightarrow u^*_\eps(x)+v^*_\eps(y)
\quad (\mu\otimes\nu)\text{-a.e.}
\]
By Fubini's theorem, there exist $y_0\in Y$ such that
$t_k:=v_{n_k}(y_0)-v^*_\eps(y_0)$ satisfies $u_{n_k}+t_k\longrightarrow u^*_\eps$ $\mu$-a.e. and $v_{n_k}-t_k\longrightarrow v^*_\eps$ $\nu$-a.e. Choose $y_0$ also so that $v_{n_k}(y_0)\leq V(y_0)<\infty$ for all $k$.
Then $t_k\leq V(y_0)-v^*_\eps(y_0)$. 

At a suitable point $x_0$ where the first convergence and the upper envelope hold, we also have $t_k\geq u_{n_k}(x_0)+t_k-U(x_0)$. The right-hand side converges to a finite number, so $(t_k)_{k\in\N}$ is bounded
on both sides. After a further extraction, $t_k\to t\in\mathbb R$.
Set $\bar u:=u^*_\eps-t$ and $\bar v:=v^*_\eps+t$. Then $(\bar u,\bar v)$ is
optimal and, along this same subsequence,
\[
u_{n_k}\longrightarrow\bar u\quad\mu\text{-a.e.},
\qquad
v_{n_k}\longrightarrow\bar v\quad\nu\text{-a.e.}
\]
After a further extraction, we may also assume
\[
\frac{d\mu_{n_k}}{d\mu}
=\exp\!\left(\frac{u_{n_k}-u_{n_k+1}}{\varepsilon}\right)
\longrightarrow1\quad\mu\text{-a.e.},
\]
since $\frac{d\mu_{n_k}}{d\mu}\to1$ in $L^1(\mu)$. Thus
$u_{n_k+1}-u_{n_k}\to0$ $\mu$-almost everywhere, and also
$u_{n_k+1}\to\bar u$ along this same subsequence.
We keep the Sinkhorn iterates in all subsequent comparisons.

We prove the assertion for $u_n$. Reverse Fatou's lemma gives
$A\leq\int_X\bar u\,d\mu$. Set $r:=\int_X\bar u\,d\mu-A\geq0$ and assume for a contradiction
that $r>0$.

For $m\in\mathbb N$, define $\hat u_1^m:=u_1+\min\{m,\bar u-u_1\}
            =\min\{u_1+m,\bar u\}$,
with $\hat v_1^m:=(\hat u_1^m)^{(c,\eps)}$ and, for $n\geq1$, do a Sinkhorn iterate
\[
\hat u_{n+1}^m=(\hat v_n^m)^{(c,\eps)},
\qquad
\hat v_{n+1}^m=(\hat u_{n+1}^m)^{(c,\eps)}.
\]
The initial comparison potential
$\hat u_1^m$ belongs to $L^1(\mu)$.
Since $\hat u_1^m\leq\bar u$, its Gibbs density when paired
with $\bar v$ is bounded by the optimal Gibbs density, which
has integral one by Theorem~\ref{thm:intro-attainment}.
Thus $D_\varepsilon(\hat u_1^m,\bar v)>-\infty$.
Lemma~\ref{cepsTransformExistanceUniqueness} and
Proposition~\ref{Dual:TransformProperties}(i) ensure that the
auxiliary iteration is well defined in
$L^1(\mu)\times L^1(\nu)$ and retains finite dual value.
Taking the completed pair $(\hat u_1^m,\hat v_1^m)$ as the
initialization in~\eqref{SinkhornAlgorithm},
Corollary~\ref{PointwiseConvergentSubsequence} applies to the
subsequent auxiliary iterates.

Since $\hat u_1^m\leq u_1+m$ and $\hat u_1^m\leq\bar u$, by Proposition~\ref{prop:MonotonicityOfItterates}
\[
\hat u_n^m\leq u_n+m,
\qquad
\hat u_n^m\leq\bar u,
\qquad
\hat v_n^m\geq\bar v.
\]
Moreover, the auxiliary $u$-means increase, so Jensen's inequality gives
\[
\bar v\leq\hat v_n^m
\leq c_\mu-\int_X\hat u_n^m\,d\mu
\leq c_\mu-\int_X\hat u_1^m\,d\mu=:V_m\in L^1(\nu).
\]
For fixed $m$, apply Corollary~\ref{PointwiseConvergentSubsequence}
to the auxiliary pairs with indices $n_k$, and pass to a common further
subsequence. The same Fubini construction, now with the two-sided
bound $\bar v\leq\hat v_n^m\leq V_m$, gives a finite constant
$\lambda_m\geq0$ such that
\[
\hat u_{n_k}^m\longrightarrow\bar u-\lambda_m\quad\mu\text{-a.e.},
\qquad
\hat v_{n_k}^m\longrightarrow\bar v+\lambda_m\quad\nu\text{-a.e.}
\]
Dominated convergence gives the convergence also in $L^1(\nu)$.

By Egorov's theorem, for each $\delta>0$ there is a measurable set
$E_\delta\subset X$ with $\mu(E_\delta)<\delta$ such that
$u_{n_k}\to\bar u$ uniformly on $E_\delta^c$. Consequently,
\[
\lim_{k\to\infty}\int_{E_\delta}u_{n_k}\,d\mu
=\int_{E_\delta}\bar u\,d\mu-r.
\]
The auxiliary dual values increase to a finite limit $L_m$. Since their
Gibbs measures have mass one, reverse Fatou's lemma on $E_\delta^c$
(using $\hat u_n^m\leq\bar u$), the comparison on $E_\delta$, and
the $L^1$ convergence of $\hat v_{n_k}^m$ yield
\begin{align*}
L_m
&=\lim_{k\to\infty}
  \left(\int_X\hat u_{n_k}^m\,d\mu
       +\int_Y\hat v_{n_k}^m\,d\nu\right)\\
&\leq\int_{E_\delta^c}(\bar u-\lambda_m)\,d\mu
      +\lim_{k\to\infty}\int_{E_\delta}(u_{n_k}+m)\,d\mu
      +\int_Y(\bar v+\lambda_m)\,d\nu\\
&=D_\varepsilon(\bar u,\bar v)-r
   +(m+\lambda_m)\mu(E_\delta).
\end{align*}
Here $m$, the common subsequence, and $\lambda_m$ are fixed before
$\delta\downarrow0$. Hence $L_m\leq D_\varepsilon(\bar u,\bar v)-r$.
On the other hand, $\hat u_1^m\uparrow\bar u$ in $L^1(\mu)$ as
$m\to\infty$, while the Gibbs densities of $(\hat u_1^m,\bar v)$
increase to the optimal density and are dominated by it. Convergence
of both terms in the dual functional therefore gives $D_\varepsilon(\hat u_1^m,\bar v)
\longrightarrow D_\varepsilon(\bar u,\bar v)$.

Choose $m$ so large that
$D_\varepsilon(\hat u_1^m,\bar v)>
D_\varepsilon(\bar u,\bar v)-r$. Coordinate maximization and
monotonicity of the auxiliary iteration give
\[
L_m\geq D_\varepsilon(\hat u_1^m,\hat v_1^m)
\geq D_\varepsilon(\hat u_1^m,\bar v)
>D_\varepsilon(\bar u,\bar v)-r,
\]
This is a contradiction and we conclude $r = 0$. As $\int_X u_n \, d\mu$ is an increasing sequence of real numbers, convergence along any subsequence is sufficient to identify the limit of the whole sequence $\int_X\bar u\,d\mu=A$. 

Analogously, for the sequence $\int_Y v_n \, d\nu$ , interchange $X$ and $Y$ and use the completed
half-step pairs $(v_n,u_{n+1})$, for which $u_{n+1}=(v_n)^{(c,\eps)}$ and
$v_{n+1}=((v_n)^{(c,\eps)})^{(c,\eps)}$. Along the selected common subsequence these converge
pointwise to $(\bar v,\bar u)$. Repeating the previous argument provides that $B = \lim_n B_n = \int_Y \bar{v} d\nu$ as required. Define 
\[
\check v_1^m:=\min\{v_1+m,\bar v\},
\qquad
\check u_2^m:=(\check v_1^m)^{(c,\eps)},
\]
followed by
$\check v_{n+1}^m=(\check u_{n+1}^m)^{(c,\eps)}$ and
$\check u_{n+2}^m=(\check v_{n+1}^m))^{(c,\eps)}$.
Then $\check v_n^m\leq v_n+m$, $\check v_n^m\leq\bar v$, and
\[
\bar u\leq\check u_{n+1}^m
\leq c_\nu-\int_Y\check v_1^m\,d\nu\in L^1(\mu).
\]
The same argument, applying the corollary with the spaces interchanged,
excludes the defect $\int_Y\bar v\,d\nu-B$.
Both conclusions use the same fixed pair $(\bar u,\bar v)$ and mean limits $A,B$.

\end{proof}

\begin{proof}[Proof of Theorem \ref{cor:intro-sinkhorn}]
Let $\{(u_n, v_n)\}_{n\in\N}$ be the Sinkhorn iterates. Let $(\Bar{u}, \Bar{v})$ be the maximisers supplied by Lemma~\ref{IntegralsConverge}, by
Proposition~\ref{Dual:TransformProperties}(i),
\[
\mathrm{D}_\eps(u_n, v_n) = \int_X u_n \, d\mu + \int_Y v_n \, d\nu \rightarrow \int_X \Bar{u}\, d\mu + \int_{Y} \Bar{v} \, d\nu = \mathrm{D}_\eps(\Bar{u_n}, \Bar{v_n}).
\]
Set $B_n:=\int_Yv_n\,d\nu$ and $B:=\int_Y \Bar{v}\,d\nu$.
The pairs $(u_n+B_n,v_n-B_n)$ have the same dual values and zero
$\nu$-mean in the second component. Theorem~\ref{thm:intro-maximizing}
therefore gives
\[
u_n+B_n\longrightarrow\bar u+B\quad\text{in }L^1(\mu),
\qquad
v_n-B_n\longrightarrow\bar v-B\quad\text{in }L^1(\nu).
\]
Since $B_n\to B$, the Sinkhorn iterates satisfy
\[
u_n\longrightarrow u_\eps^*\quad\text{in }L^1(\mu),
\qquad
v_n\longrightarrow v_\eps^*\quad\text{in }L^1(\nu).
\]
Thus the initialization selects a fixed normalization of the optimal
pair. The convergence of the Gibbs measures was proved above; moreover,
Lemma~\ref{lemma:AttainmentGapDivergence} gives
\[
\mathrm{KL}(\gamma^*\Vert\gamma_n)
=\frac{D_\varepsilon(\bar u,\bar v)-D_\varepsilon(u_n,v_n)}{\varepsilon}
\longrightarrow0.
\]
\end{proof}

\section{Zero-temperature limit ($\varepsilon\to 0^+$)}\label{sec:zerotemp}

We study the vanishing-entropy limit of entropic optimal transport
for costs satisfying \eqref{eq:cost-assumptions}. As explained in
the introduction, the limiting dual problem is formulated with
the constraint $u(x)+v(y)\leq c(x,y)$ imposed only
$\mu\otimes\nu$-almost everywhere. This formulation reflects the
invariance of entropic optimal transport under modifications of
the cost on $\mu\otimes\nu$-null sets. Even lower semicontinuity
of $c$ does not suffice to recover the classical
Monge--Kantorovich problem in the vanishing-entropy limit,
as shown in \cite[Example~5.2]{NutWie22}. Upper semicontinuity,
on the other hand, allows one to recover the pointwise dual
constraint by choosing suitable representatives of the potentials;
see \cite[Lemma~2.6]{NutWie22}. However, this assumption alone
does not guarantee the existence of a minimiser in the primal problem for classical optimal transport.

When $c$ is continuous, the entropic optimal plans and suitably
normalised dual potentials converge, up to subsequences, to
optimal transport plans and Kantorovich potentials, respectively.
The convergence is narrow for the plans and strong in
$L^1(\mu)\times L^1(\nu)$ for the potentials. The continuous-cost
case has been studied in \cite{NutWie22}.

Here we prove weak convergence of the potentials under \eqref{eq:cost-assumptions} to the product almost everywhere Dual problem. upper-semi continuity of the cost is sufficient to recover weak convergence to classical Kantorovich potentials.

\begin{lemma}\label{Zero:WeakDuality}
Let $X$ and $Y$ be Polish spaces, $\mu \in \mathcal{P}(X)$ and $\nu \in \mathcal{P}(Y)$ be probability measures, and 
$c:X\times Y \rightarrow \R$ be a cost function  satisfying \eqref{eq:cost-assumptions}. Then, for each $\eps > 0$,
\begin{equation}
\sup_{(u, v) \in \mathcal A_{\mu\otimes\nu}(c)} \int_X u \,d\mu + \int_Y v\, d\nu \leq \inf_{\substack{\gamma\in\Pi(\mu,\nu)\\ \gamma \ll \mu\otimes\nu}} \int_{X\times Y} c \, d\gamma \leq \mathrm{OT}_\eps(c, \mu, \nu)
\end{equation}
\end{lemma}
\begin{proof}
Assume that $(u, v) \in \mathcal A_{\mu\otimes\nu}(c)$ then for all $\gamma\in\Pi(\mu,\nu)$ such that $\gamma \ll \mu\otimes\nu$, then
\[
\int_X u \,d\mu + \int_Y v\, d\nu = \int_{X\times Y}u(x) + v(y)d\gamma \leq \int_{X\times Y}c(x, y)d\gamma.
\]
Notice that the above inequality holds for every $\gamma$, so we conclude by just taking the supremum over $(u,v)$ and infimum over such $\gamma$. For the second inequality, fix $\eps > 0$. For $\gamma \in \Pi(\mu, \nu)$ if $\gamma \not \ll \mu\otimes \nu$ then $\mathrm{KL}(\gamma \vert\vert \mu\otimes\nu) = + \infty$ and we have nothing to prove. Otherwise, if $\gamma\in\Pi(\mu,\nu)$ such that $\gamma \ll \mu\otimes\nu$
$$
\mathrm{OT}_\eps(c, \mu, \nu) = \inf_{\substack{\gamma\in\Pi(\mu,\nu)\\ \gamma \ll \mu\otimes\nu}} \int_{X\times Y} c \, d\gamma  + \eps\mathrm{KL}(\gamma \, \vert\vert\, \mu\otimes \nu)\geq \inf_{\substack{\gamma\in\Pi(\mu,\nu)\\ \gamma \ll \mu\otimes\nu}} \int_{X\times Y} c \, d\gamma,
$$
since $\mathrm{KL}(\gamma \, \vert\vert\, \mu\otimes \nu)\geq 0$ for all $\gamma\in\Pi(\mu,\nu)$ .
\end{proof}

\subsection{Proof of Theorem \ref{thm:intro-uniform}}

\begin{proof}[Proof of Theorem \ref{thm:intro-uniform}]

We show that $\left\{u_\eps\,:\, \eps >0 \right\} \subseteq L^1(\mu)$ are uniformly integrable. As $(u_\eps, v_\eps)$ are fixed points of the $(c, \eps)$-transform with the normalisation, $\int_X u_\eps d\mu = \mathrm{OT}_\eps[c, \mu, \nu]$ and $\int_Y v_\eps \, d\nu = 0$, by proposition \ref{Dual:TransformProperties} (ii),
$$
u_\eps(x) - \int_X u_\eps d\mu \leq \int_{Y} c(x, y) d\nu - \mathrm{OT}_\eps[c,\mu,\nu].
$$
Thus,
\begin{equation}
u_\eps(x) \leq \int_Y c(x, y)\, d\nu(y) - \int_{X} \phi \, d\mu - \int_Y \psi\, d\nu \in L^1(\nu).
\end{equation}

\noindent For the lower bound we consider proposition \ref{Dual:TransformLowerBound} and that,
$$
u_\eps(x) \geq  \mathrm{OT}_\eps[c,\mu,\nu]+\phi(x)-\int_X\phi\, d\mu-\int_{Y} \tilde{c}_\mu(y) \exp\left(\frac{u_\eps(x) + v_\eps(y) - c(x, y)}{\eps} \right)d\nu.
$$
Since for each $\eps > 0$, $\exp\left(\frac{u_\eps(x) + v_\eps(y) - c(x, y)}{\eps}\right) \in \Pi(\mu, \nu)$ using appendix \ref{App:KernalUniformIntegrability} (where the `wrong' marginal converges in total variation as it is the constant sequence $ \mu$) this lower bound is uniformly integrable, thus as $u_\eps(x)$ is upper and lower bounded by families of uniformly integrable sequences, $u_\eps$ are uniformly integrable.

The proof for $\{v_\eps\, : \, \eps > 0\}$ is equivalent with the detail that $-\mathrm{OT}_\eps \leq - \int_X \phi(x) \, d\mu - \int_Y \psi(y) \, d\nu$ for all $\eps> 0$, where $\phi(x) + \psi(y) \leq c(x,y)$. Joint extraction allows for the assertion that a subsequence weakly converges in both spaces simultaneously.
\end{proof}

\begin{lemma}\label{Zero:CollectionPointsSmall} Let $X$ and $Y$ be Polish spaces,
$\mu\in\mathcal P(X)$ and $\nu\in\mathcal P(Y)$ be probability measures, and $c:X\times Y\to\mathbb R\cup\{+\infty\}$ be Borel measurable cost satisfying \eqref{eq:cost-assumptions}.  Let $(\varepsilon_k)_{k\in\mathbb N}$ be a sequence of positive
numbers with $\varepsilon_k\downarrow0$.
For each $k\in\N$, let
$(u_{\varepsilon_k},v_{\varepsilon_k})\in L^1(\mu)\times L^1(\nu)$
be a maximiser of the entropic dual functional $D_{\varepsilon_k}$. Suppose that, along this same sequence, 
$u_{\eps_k} \rightharpoonup u_0$ and $v_{\eps_k} \rightharpoonup v_0$. Then 
\[
 u_0(x)+v_0(y)\leq c(x,y)
 \qquad\text{for }(\mu\otimes\nu)\text{-almost every }(x,y).
\]
\end{lemma}
\begin{proof}
We argue by contradiction. Suppose there exist $C \subseteq X \times Y$, with $\mu\otimes\nu(C) = \delta > 0$ and $u_0(x) + v_0(y) > c(x, y)$ for all $(x, y) \in C$. Then by Jensen's inequality,
$$
1 \geq \int_{C} \exp\left(\frac{u_{\eps_k} + v_{\eps_k} - c}{\eps_k} \right) d\mu\otimes\nu\geq \delta\exp\left(\frac{\int_C u_{\eps_k} + v_{\eps_k} - c\, d\mu\otimes\nu}{\delta\eps_k } \right).
$$
Rearranging the extreme left and right hand sides yeilds,
\[
\int_C(u_{\varepsilon_k}+v_{\varepsilon_k}-c)\,d\mu\otimes\nu
\leq
\varepsilon_k\delta\ln\frac1\delta.
\]
Passing to the limit as $k \rightarrow \infty$, by the weak convergence argument above gives
\[
\int_C(u_{0}+v_{0}-c)\,d\mu\otimes\nu \leq 0
\]
But $u_0 + v_0 - c > 0$ on $C$ and $\mu\otimes\nu(C) > 0$, we conclude for a contradiction that,
\[
\int_C(u_{0}+v_{0}-c)\,d\mu\otimes\nu > 0.
\]
Thus $\mu\otimes\nu(C) = 0$ as required.
\end{proof}

\subsection{Proof of Theorem \ref{thm:intro-zero-limit}}

Now, we are able to prove the strong duality in Optimal Transport Theory in~\ref{thm:intro-zero-limit}.

\begin{proof}[Proof of Theorem \ref{thm:intro-zero-limit}:]
Let $\eps_k\downarrow 0$. By theorem \ref{thm:intro-uniform}, possibly passing to a subsequence, we may take $u_{\eps_k} \rightharpoonup u_0$, $v_{\eps_k} \rightharpoonup v_0$. Then by theorem \ref{thm:intro-existance} and lemma \ref{Zero:WeakDuality},
$$
\inf_{\substack{\gamma\in\Pi(\mu,\nu)\\ \gamma \ll \mu\otimes\nu}} \int_{X\times Y} c \, d\gamma \leq \lim_k \mathrm{OT}_{\eps_k}(c, \mu, \nu) = \lim_k \int_X u_{\eps_k}\, d\mu + \int_Y v_{\eps_k} d\nu = \int_X u_0\, d\mu + \int_Y v_0 \,d\nu.
$$
By lemma \ref{Zero:CollectionPointsSmall} we have that, $u_0 + v_0 \leq c(x, y)$ $\mu\otimes \nu$ almost everywhere, thus,
$$
\int_X u_0\, d\mu + \int_Y v_0 \,d\nu \leq\sup_{(u, v) \in \mathcal A_{\mu\otimes\nu}(c)} \int_X u \,d\mu + \int_Y v\, d\nu \leq \inf_{\substack{\gamma\in\Pi(\mu,\nu)\\ \gamma \ll \mu\otimes\nu}} \int_{X\times Y} c \, d\gamma
$$
we conclude that,
$$
\lim_k \mathrm{OT}_{\eps_k}(c, \mu, \nu) = \inf_{\substack{\gamma\in\Pi(\mu,\nu)\\ \gamma \ll \mu\otimes\nu}} \int_{X\times Y} c \, d\gamma.
$$
and that $(u_0, v_0)$ are maximisers of the dual problem in $ \mathcal A_{\mu\otimes\nu}(c)$. As $\mathrm{OT}_\eps(c, \mu, \nu)$ is a bounded decreasing function in $\eps$ it follows that the limit holds independent of the chosen subsequence $\eps_k$. Further, for any $\Tilde{u}_0, \Tilde{v}_0$ weak accumulation points of $(u_\eps, v_\eps)$ as $\eps \rightarrow 0$ using the above proof with a sequence of $(u_{\Tilde{\eps}_k}, v_{\Tilde{\eps}_k})$ functions with $(\Tilde{u}_0, \Tilde{v}_0)$ as their limit verifies they are also maximisers.
\end{proof}

\begin{corollary}
Let $X$ and $Y$ be Polish spaces,
$\mu\in\mathcal P(X)$ and $\nu\in\mathcal P(Y)$ be probability measures, and $c:X\times Y\to\mathbb R\cup\{+\infty\}$ be Borel measurable cost satisfying \eqref{eq:cost-assumptions}. Assume additionally that $c$ is upper semi continuous. Then,
$$
\sup_{(u, v) \in \mathcal A_{\mu\otimes\nu}(c)} \int_X u \,d\mu + \int_Y v\, d\nu = \sup_{(u, v) \in \mathcal B_{\mu, \nu}(c)} \int_X u \,d\mu + \int_Y v\, d\nu,
$$
where, $\mathcal{B}_{\mu, \nu}(c) = \left\{ (u, v) \in L^1(\mu) \times L^1(\nu) \; : \; u(x) + v(y) \leq c(x, y)\, \, \forall\,\, (x, y)\in X\times Y \right\}$ recovering the classical Optimal Transport dual problem. Any weak accumulation point of $(u_\eps, v_\eps) \in L^1(\mu)\times \L^1(\nu)$ admits representatives that are maximisers for this second supremum. Consequently,
$$
\lim_{\eps \downarrow 0}\mathrm{OT}_\eps[c, \mu, \nu]  =\inf_{\gamma \in \Pi(\mu, \nu)} \int_{X\times Y} c\, d\gamma.
$$ 
\end{corollary}
\begin{proof}
If $c$ is upper semi continuous, by \cite[Lemma 2.6]{NutWie22},  if $u(x) + v(y) \leq c(x, y)$ $\mu\otimes \nu$ almost everywhere, then there exist $\Tilde{u}  = u$ $\mu-$a.e and $\Tilde{v} =  v$ $\nu-$a.e such that $\Tilde{u}(x) + \Tilde{v}(y) \leq c(x, y)$ for all $(x, y) \in X\times Y$.

By Theorem \ref{thm:intro-zero-limit}, let $u_0, v_0$ be optimisers of the classical dual problem in $\mathcal{A}_{\mu\otimes\nu}(c)$, then,
$$
\sup_{A_{\mu\otimes\nu}(c)} \int_X u \,d\mu + \int_Y v\, d\nu = \int_{X} u_0\, d\mu + \int_Y v_0\,d\nu = \int_{X} \Tilde{u}_0\, d\mu + \int_Y \Tilde{v}_0\,d\nu \leq \sup_{\mathcal{B}_{\mu, \nu}(c)} \int_X u\, d\mu + \int_Y v \, d\nu.
$$
As infimum over larger sets are smaller, and by weak duality in classical optimal transport,
\begin{align*}
\inf_{\gamma \in \Pi(\mu, \nu)} \int_{X\times Y} c\, d\gamma &\leq \inf_{\substack{\gamma\in\Pi(\mu,\nu)\\ \gamma \ll \mu\otimes\nu}} \int_{X\times Y} c \, d\gamma \leq \sup_{A_{\mu\otimes\nu}(c)} \int_X u \,d\mu + \int_Y v\, d\nu\\
& \leq \sup_{\mathcal{B}_{\mu, \nu}(c)} \int_X u\, d\mu + \int_Y v \, d\nu \leq \inf_{\gamma \in \Pi(\mu, \nu)} \int_{X\times Y} c\, d\gamma.
\end{align*}
That all these quantities are equal proves the claim. Since any accumulation point of $(u_\eps, v_\eps)$ as $\eps\downarrow0$ is a maximum of the Dual in $A_{\mu\otimes\nu}(c)$, there is an element of their equivalence class in $L^1(\mu) \times L^1(\nu)$ that is a maximiser in $\mathcal{B}_{\mu, \nu}(c)$.
\end{proof}

\section*{Statement on LLM usage}

During the final stage of preparation of this manuscript, the authors used ChatGPT
(OpenAI) to assist with exposition, \LaTeX{} formatting, literature
searches, and the review of mathematical arguments. The authors independently checked all
mathematical arguments and references retained in the manuscript,
critically assessed the suggestions, and revised the text accordingly.
The authors take full responsibility for the content and conclusions
of this work.

\section*{Acknowledgments}

This work was supported by the National Council for Scientific and Technological Development (CNPq) and the National Fund for Scientific and Technological Development (FNDCT), Brazil, through the Institutional Capacity Building Program (PCI) at IMPA (Grant No. 402236/2026-2), and by the Natural Sciences and Engineering Research Council of Canada (NSERC) through its Alliance Grants program (QIMMIQ project, Grant No. ALLRP 592521-23). A.G. gratefully acknowledges additional support from CNPq through a Research Productivity Fellowship (Grant No. 303421/2026-6). Part of this research was performed while the
authors were visiting the Institute for Pure and Applied Mathematics (IPAM),
which is supported by the National Science Foundation
(Grant Nos. DMS-1925919 and DMS-2422832).

\bibliographystyle{abbrv}
\bibliography{refs.bib}

\appendix

\section{Appendix}\label{Appendix}

\begin{definition}[Uniform Integrability]\label{UniformIntegrability}
Given a finite measure space $(Z, \rho)$, a family $\mathcal{F} \subset L^1(\rho)$ is uniformly integrable if,
\begin{equation}
\sup_{f\in \mathcal{F}} \int_{Z} |f| \, d\rho  < + \infty,
\end{equation}
and for every $\eps > 0$ there exists a $\delta(\eps) > 0$ such that for  all measurable $A \subseteq Z$ with $\rho(A) \leq \delta(\eps)$ then,
\begin{equation}\label{Eq:UniformIntegrability}\tag{UI}
\sup_{f\in \mathcal{F}}\int_{A} |f| \, d\rho < \eps, 
\end{equation}
In particular this must also be true for the supremum over all such $A$.
\end{definition}

\begin{lemma}\label{App:FiniteUniformIntegrability}
For a finite measure space $(Z, \rho)$ and its associated $L^1(\rho)$,
\begin{enumerate}
\item[(i)] A singleton family, $\mathcal{F} = \{f\}$, is Uniformly Integrable for any $f \in L^1(\rho)$.
\item[(ii)] Given a finite number of Uniformly Integrable, $\left\{\mathcal{F}_i\right\}_{1 \leq i \leq n}$, then their union, the family $\mathcal{F}^* = \bigcup_{i=1}^n \mathcal{F}_i$, is also Uniformly integrable.
\end{enumerate}
\end{lemma}
\begin{proof}
For part $(i)$ consider the sets $P_m = \left\{ z \in Z\; :\; |f(z)| \geq m \right\}$, $m \in \N$. Since $f \in L^1(\rho)$, $\lim_m\int_{P_m} f\, d\rho \rightarrow 0$ and the claim follows. For (ii), consider $\eps^*(\delta) = \min\left\{\eps_1(\delta), ..., \eps_n(\delta)\right\}$ where $\eps_i(\delta)$ is the uniform integrability constant associated with the family $\mathcal{F}_i$. As a minimum over a finite set it is attained (so $\eps^* > 0$) and satisfies all $f \in \mathcal{F}^*$ by construction.
\end{proof}

\begin{theorem}[Dunford-Pettis, \cite{BogMeasure} theorem 4.7.18]\label{DunfordPettis}
Given a finite measure space $(Z, \rho)$ and a family of functions $\mathcal{F} \subset L^1(\rho)$,  $\mathcal{F}$ is pre-compact for the weak topology, $\sigma\big(L^1(\rho), L^\infty(\rho)\big)$, if and only if it is uniformly integrable.
\end{theorem}

\begin{definition}[Total Variation]
Consider a Measurable space $(Z, \sigma(Z))$, and the space of finite signed measure on $Z$, $\mathcal{M}(Z)$. For two measures $\rho_1, \rho_2$ the total variation distance between them, $TV(\rho_1, \rho_2)$ is defined,
$$
\mathrm{TV}(\rho_1, \rho_2) = \sup\bigg\{ \big|\rho_1(A) - \rho_2(A)\big|\: : \: A \in \sigma(Z)  \bigg\}.
$$
\end{definition}

\begin{theorem}[Pinsker's Inequality, \cite{VilON} Remark 22.12]\label{Theorem:Pinsker}
Given a Measurable space $(Z, \sigma(Z))$, then the following holds for all probability measures $\rho_1, \rho_2 \in \mathcal{P}(Z)$,
\begin{equation}
\mathrm{TV}(\rho_1, \rho_2) \leq \sqrt{\frac{1}{2}\mathrm{KL}(\rho_1\, \vert \vert \, \rho_2)\,}.
\end{equation}
\end{theorem}
\noindent Notably since $TV$ is symmetric the inequality also holds with $\mathrm{KL}(\rho_2\, \vert \vert \, \rho_1)$.

\begin{proposition}\label{App:KernalUniformIntegrability}
Let $(X, \sigma(X))$ and $(Y, \sigma(Y))$ be measurable Polish spaces, $\mu \in \mathcal{P}(X)$, $\nu \in \mathcal{P}(Y)$ and $\phi \in L^1(\mu)$. Given a sequence of measures $\gamma_n \ll \mu\otimes\nu$ such that $\gamma_n \in \Pi(\mu, \nu_n)$ with $\lim_n \mathrm{TV}(\nu_n, \nu) \rightarrow 0$. Then the functions,
$$
\psi_n(y) = \int_{X} \phi(x) \frac{d\gamma_n}{d\mu\otimes\nu}(x,y) d\mu
$$
are uniformly integrable in $L^1(\nu)$.
\end{proposition}
\begin{proof}
By Jensen's inequality, $||\psi_n||_{L^1(\nu)} \leq ||\phi||_{L^1(\mu)}$,
$$
\int_{Y} |\psi| d\nu = \int_{Y }\left|\int_{X} \phi(x)\frac{d\gamma_n}{d\mu\otimes\nu}(x,y) d\mu \right| d\nu \leq \int_{X\times Y} |\phi(x)|d\gamma_n = \int_{X} |\phi|d\mu.
$$

For the remainder of the proof we consider given $\delta > 0$. For each $m \in \N$, consider the sets $A_m = \left\{x \in X\, :\, |\phi(x)| \geq m \right\}$. Since $\phi(x) \in L^1(\mu)$, then $\lim_{m} \int_{A_m} |\phi(x)| \, d\mu \rightarrow 0$, choose $m'(\delta) < +\infty $ such that $\int_{A_{m'}} |\phi(x)| d\mu \leq \frac{\delta}{3}$.

For any set $B \subseteq Y$, we consider,
$$
\int_{B} |\psi_n(y) | d\nu = \int_{X\times B} |\phi(x)| d\gamma_n \leq \int_{A_{m'}}  |\phi(x)| d\mu + \int_{B\cap A_{m'}^c} |\phi(x)|d\gamma_n \leq \frac{\delta}{3} + m'\nu_n(B).
$$
Choose $n'(\delta)$ such that for $n \geq n'$, $\mathrm{TV}(\nu_{n'}, \nu_n)) \leq \frac{\delta}{3}$ and $B$ such that $\nu(B) \leq \frac{\delta}{3m'}$, then
$$
\int_{B} |\psi_n(y) | d\nu \leq \frac{\delta}{3} + \frac{\delta}{3} + m'\nu(B) \leq \delta
$$
Take $\eps^*(\delta) = \min\left\{\frac{\delta}{3m'(\delta)}, \eps_1(\delta), ..., \eps_{n'}(\delta) \right\} > 0$, where $\eps_i(\delta)$ is sufficient for the singleton family $\{\psi_i\}$, to prove the claim.
\end{proof}

\begin{lemma}[Weak lower semicontinuity of the exponential integral]
\label{App:WeakUpperSemiContinuityOfD}
Let $(Z,\mathcal A,\rho)$ be a finite measure space. The functional $E:L^1(\rho)\longrightarrow[0,+\infty]$ 
\[
E(h):=\int_Z e^{h(z)}\,d\rho(z),
\]
is convex and lower semicontinuous with respect to the weak topology of $L^1(\rho)$.
\end{lemma}

\begin{proof}
Let $\{q_n\}_{n\ge1}$ be an enumeration of the rational
numbers. For $N\ge1$, define $\exp_N(x)
:= \max_{1\le n\le N}\left\{ e^{q_n}+(x-q_n)e^{q_n}\right\}$ and $E_N(h):=\int_Z\exp_N(h)\,d\rho$. Since $\exp_N$ is the maximum of finitely many affine functions, $\exp_N(h)\in L^1(\rho)$ whenever $h\in L^1(\rho)$. By convexity of the exponential function, $e^{q_n}+(x-q_n)e^{q_n}\le e^x$
for every $x\in\mathbb R$ and $n \in \N$. The density of the rationals therefore gives $\exp_N(x)\uparrow e^x$
for every $x\in\mathbb R$. Moreover, $\exp_1(h)=e^{q_1}+(h-q_1)e^{q_1}\in L^1(\rho)$.

Applying monotone convergence to the nonnegative
functions $\exp_N(h)-\exp_1(h)$, we obtain
\[
E(h)
=
\int_Z e^h\,d\rho
=
\sup_{N\ge1}\int_Z\exp_N(h)\,d\rho
=
\sup_{N\ge1}E_N(h).
\]

Fix $N$ and let $h_m\rightharpoonup h$ weakly in
$L^1(\rho)$.
Choose a Borel partition
$\{\Omega_n^N\}_{n=1}^N$ of $\mathbb R$ by assigning
each $x$ to the smallest index at which the maximum
defining $\exp_N(x)$ is attained.
Thus $\exp_N(x)=e^{q_n}+(x-q_n)e^{q_n}$
for $x\in\Omega_n^N$. Define the measurable partition $A_n:=\{z\in Z:h(z)\in\Omega_n^N\}$, $n=1,\ldots,N$. These sets depend on $h$ and $N$, but are independent of $m$.

For every $n\le N$ and every $z\in Z$, $\exp_N(h_m(z))
\ge
e^{q_n}+(h_m(z)-q_n)e^{q_n}$, with equality for $h$ on $A_n$. Since $e^{q_n}\mathbf1_{A_n}\in L^\infty(\rho)$, weak convergence yields
\[
\begin{aligned}
\liminf_{m\to\infty}E_N(h_m)
&\ge
\liminf_{m\to\infty}
\sum_{n=1}^N
\int_{A_n}
\left[e^{q_n}+(h_m-q_n)e^{q_n}\right]\,d\rho\\
&=
\sum_{n=1}^N
\int_{A_n}
\left[e^{q_n}+(h-q_n)e^{q_n}\right]\,d\rho= E_N(h).
\end{aligned}
\]

More generally, for each fixed $\phi$, the partition
constructed above defines the weakly continuous
affine functional
\[
\phi\longmapsto
\sum_{n=1}^N
\int_{A_n}
\left[e^{q_n}+(\phi-q_n)e^{q_n}\right]\,d\rho.
\]
This functional is bounded above by $E_N(h)$ for
every $\phi\in L^1(\rho)$ and equals $E_N(h)$ at $\phi=f$.
As $\phi$ ranges over $L^1(\rho)$, these affine
functionals therefore have supremum $E_N$.
Consequently, $E_N$ is weakly lower semicontinuous. Finally, since $E=\sup_{N\ge1}E_N$, the functional $E$ is weakly lower semicontinuous as a supremum of weakly lower semicontinuous functionals.
\end{proof}

\end{document}